\documentclass[11pt,letterpaper]{amsart}

\usepackage{txfonts} %%%%%%%%字体 $\lambda$
\usepackage{bm}

\usepackage{color,xcolor}

 \usepackage[colorlinks,linkcolor=blue,citecolor=blue]{hyperref}

\theoremstyle{plain}

\usepackage{xcolor}
\usepackage{soul}
\usepackage{cancel}
\usepackage[final]{changes}
\definechangesauthor[name={Your Name}, color=blue]{me}

\usepackage{ulem}

\newtheorem{theorem}{Theorem}[section]
\newtheorem{lemma}[theorem]{Lemma}

\usepackage{amsthm}

\theoremstyle{definition}
\newtheorem{definition}[theorem]{Definition}

\newtheorem{proposition}[theorem]{Proposition}
\theoremstyle{remark}

\numberwithin{equation}{section}

\begin{document}

\title[The Dirichlet problem for fully nonlinear equations]
% {Fully non-linear elliptic equations on complex manifolds. II}
  {The Dirichlet problem for fully nonlinear elliptic equations on complex manifolds}

%    Only \author and \address are required; other information is
%    optional.  Remove any unused author tags.

%    author one information
%\author[R.-R. Yuan]{Rirong Yuan}
\author{Rirong Yuan}
 \address{School of Mathematics, South China University of Technology, Guangzhou 510641, China}
%\curraddr{}
  \email{yuanrr@scut.edu.cn}
%\email{ }
% \email{yuanrr@scut.edu.cn; rirongyuan@stu.xmu.edu.cn}
%\thanks{Research supported in part by the National Natural Science Foundation of China (Grant No. 11801587).}
%\thanks{The author is supported by the National Natural Science Foundation of China under Grant No. 11801587.}

%    \subjclass is required.
% \subjclass[2010]{35J15, 53C21, 53A30, 58J05, 45J60.}

%\date{ }
% \date{\today}

\dedicatory{}

\begin{abstract} 
In this paper, we solve the Dirichlet problem for nondegenerate Hessian-type fully nonlinear equations on Hermitian manifolds under optimal assumptions.
\end{abstract}

\maketitle

% \tableofcontents

%\setcounter{section}{-1}

\section{Introduction}
\label{sec1-introduction}  

Let $(\bar M, \omega)$ be a 
Hermitian manifold with boundary $\partial M$ and of complex dimension $n\geq 2$,
where
% $J$ is the complex structure, and   
$\omega=\sqrt{-1}g_{i\bar j}\, \mathrm{d}z^i\wedge \mathrm{d}\bar z^j$ 
is the K\"ahler form.
Let
$\chi= \sqrt{-1}\chi_{i\bar j} \, \mathrm{d}z^i\wedge \mathrm{d}\bar z^j$ be a smooth real  $(1,1)$-form  on $\bar M\equiv M\cup\partial M$, where $M$ denotes the interior.  
We consider the Dirichlet problem for fully nonlinear elliptic equation
\begin{equation}\label{mainequ-Dirichlet}
\begin{aligned}
	F(\chi+\sqrt{-1}\partial\overline{\partial}u)=\psi \mbox{ in } \bar M, \quad u=\varphi  \mbox{ on }  \partial M,
\end{aligned}
\end{equation}    
for  given sufficiently smooth functions $\psi$  and $\varphi$. 
The operator takes the form 
\begin{equation} 
\label{Hessian-form1}
\begin{aligned} 	F(\chi+\sqrt{-1}\partial\overline{\partial}u)\equiv f(\lambda[\chi+\sqrt{-1}\partial\overline{\partial}u]),
\end{aligned}
\end{equation}
where $\lambda[\chi+\sqrt{-1}\partial\overline{\partial}u]=(\lambda_1,\cdots,\lambda_n)$ denotes 
%an $n$-tuple consisting of 
%the $n$-tuple   of
an $n$-tuple   of  eigenvalues of   $\chi+\sqrt{-1}\partial\overline{\partial}u$ with respect to $\omega$. 
Henceforth, 
% as suggested in
%by Caffarelli-Nirenberg-Spruck 
%  \cite{CNS3},  
$f$ is a smooth symmetric function defined in an open symmetric convex cone  
$\Gamma\subset \mathbb{R}^n$, 
with vertex at the origin 
and  %nonempty boundary 
$\partial \Gamma\neq\emptyset$,  
%containing the positive cone $\Gamma_n$, i.e.,
$$\Gamma_n\equiv \big\{(\lambda_1,\cdots,\lambda_n)\in \mathbb{R}^n: \mbox{ each component } \lambda_i>0 \big\}\subseteq\Gamma.$$  
In addition, we assume that $f$ satisfies the following fundamental hypotheses:
\begin{equation}
\label{elliptic}
\begin{aligned} 
	f_{i}(\lambda)=f_{\lambda_i}(\lambda)
	\equiv\frac{\partial f}{\partial \lambda_{i}}(\lambda) > 0 \mbox{ in } \Gamma, \,\, \forall 1\leq  i\leq  n,
\end{aligned}
\end{equation}  
\begin{equation}\label{concave}\begin{aligned}
	\mbox{$f$ is a concave function in $\Gamma$,}
	\end{aligned}\end{equation} 
	%and
	\begin{equation}
\label{nondegenerate}
\begin{aligned}
	\inf_M\psi>\sup_{\partial\Gamma} f,  
\end{aligned}
\end{equation} 
%\begin{equation}
%	\label{nondegenerate}
%	\begin{aligned} 
%		\sup_{\partial\Gamma} f<\inf_M\psi \leq  \sup_M \psi<\sup_\Gamma f, 
%	\end{aligned}
%\end{equation} 
where  $$\underset{\partial\Gamma}{\sup} f \equiv \underset{\lambda_0\in\partial\Gamma}{\sup} \underset{\lambda\to\lambda_0}{\limsup}f(\lambda). $$ 

% Conditions   \eqref{elliptic} and \eqref{concave} allow the important case: \begin{equation}		\begin{aligned}  	f=  \sigma_k^{1/k} \,\, (2\leq  k\leq  n), \mbox{ or } f=(\sigma_k/\sigma_l)^{\frac{1}{k-l}}		\,\, (1\leq   l<k\leq  n), 		\mbox{ } \Gamma=\Gamma_k, 		\nonumber  \end{aligned}  	\end{equation}    where  $\sigma_k$ is the $k$-th elementary symmetric function,   $\Gamma_k$ is  the $k$-th G{\aa}rding cone. 
%This is a fully nonlinear  equation of similar type to the Hessian equations on which there is a huge amount of literature starting from the seminal work of Caffarelli-Nirenberg-Spruck \cite{CNS3}. %who extended the work of Ivochkina \cite{Ivochkina1981} on equations of Monge-Amp\`ere type.
%In real variables,  the study of equations of this type was pioneered by Caffarelli-Nirenberg-Spruck \cite{CNS3}.    
%

Following \cite{CNS3} we call  $u$ an \textit{admissible} function, if %for all $z\in M$ 
at each point $z$
\begin{align*}
\lambda[\chi+\sqrt{-1}\partial\overline{\partial}u] 
(z)
\in \Gamma.
\end{align*}%Note that the eigenvalues of linearlized operator of  \eqref{equ1-main}  at $u$ are precisely given by
%\[f_1(\lambda), f_2(\lambda), \cdots, f_n(\lambda) \mbox{ for } \lamda= \lambda(\omega^{-1}(\chi+\sqrt{-1}\partial\overline{\partial}u)).\] 
The condition \eqref{elliptic} ensures the ellipticity of 
\eqref{mainequ-Dirichlet}
at admissible solutions, while \eqref{nondegenerate} prevents the equation from degeneracy. 
Assumption \eqref{concave} guarantees that $F(\tilde{\chi})$ is concave for $\tilde{\chi}$ with $\lambda(\tilde{\chi})\in\Gamma$.
These conditions allow us to apply the Evans-Krylov theorem to obtain $C^{2,\alpha}$-bounds from \textit{a priori} estimates up to second order
\begin{equation}
\label{Hessian-estimate1}
\begin{aligned}
	\sup_M|\partial\overline{\partial} u|\leq C. 
\end{aligned}
\end{equation}

The study of equations of this type was pioneered 
%The equations of this type was first studied 
by Caffarelli-Nirenberg-Spruck \cite{CNS3}.
% In   \cite{CNS3} they studied the Dirichlet problem on certain doumains in $\mathbb{R}^n$.  
%
Perhaps   the most important operator of the form  \eqref{Hessian-form1} is the complex Monge-Amp\`ere operator, where we take $f(\lambda)=\sum_{i=1}^n\log\lambda_i$ and $\Gamma=\Gamma_n$.   The complex  Monge-Amp\`ere equation has played a significant role in Yau's  \cite{Yau78}  proof of Calabi's conjecture in connection with
% in relation to
the Ricci curvature   and volume form over K\"ahler manifolds.
Over the past decades,
their work has \added{had} fundamental impact in the study of fully nonlinear equations of elliptic and parabolic type. More recently, Guan \cite{Guan12a} and Sz\'ekelyhidi \cite{Gabor} made important contributions to 
%the subject
the notion of subsolution, which is   
a key ingredient for 
a priori estimates and solvability of fully nonlinear 
elliptic
equations  on closed  manifolds  (compact without boundary).  

The Dirichlet problem for complex Monge-Amp\`ere equation in $\mathbb{C}^n$ was solved by  Caffarelli-Kohn-Nirenberg-Spruck
\cite{CKNS2} on strictly pseudoconvex domains.
In \cite{Guan1998The}  Guan  extended their result   to arbitrary bounded smooth domains in $\mathbb{C}^n$, 
%replacing the strict  pseudoconvexity of $\partial\Omega$ by 
assuming the existence of \added{a} subsolution.   Assuming a strict subsolution,  Li \cite{LiSY2004} treated the Dirichlet problem for  certain Hessian equations satisfying  on   bounded domains under additional assumptions 
\begin{equation}
\label{unbounded-1}
\lim_{t\to+\infty} f(\lambda_1,\cdots,\lambda_{n-1},\lambda_n+t) =+\infty, \quad \forall \lambda\in \Gamma,
\end{equation} 
and
\begin{equation}
\label{addistruc}
\lim_{t\to+\infty} f(t\lambda)>f(\mu),  \quad \forall \lambda, \,\, \mu\in \Gamma.
\end{equation}
Nevertheless,
%as is well known,   
the existence and regularity of \added{solutions to the} Dirichlet problem for general fully nonlinear elliptic equations
are widely open  on  complex manifolds. 
The primary \replaced{obstacle}{obstruction} is \added{the} gradient estimate (first-order estimate).  Recently, given the subsolution assumption, the author \cite{yuan1-complex} solved the Dirichlet problem for general Hessian type fully nonlinear equations satisfying 
\eqref{concave} and \eqref{unbounded-1}. 

The aim of this paper is to 
solve the Dirichlet problem \eqref{mainequ-Dirichlet} under the optimal assumptions.   
To this end, we require the notion of \textit{admissible} subsolution.
\begin{definition}
We say that a $C^2$-function  $\underline{u}$ is an admissible subsolution of the Dirichlet problem~\eqref{mainequ-Dirichlet}, if $\underline{u}$ is an admissible function subject to
\begin{equation}
	\label{subsolution1}
	\begin{aligned}
		F(\chi+\sqrt{-1}\partial\overline{\partial}\underline{u})\geq  \psi \mbox{ in } \bar M, \quad   \underline{u}=\varphi 
		\mbox{ on } \partial M.
	\end{aligned}
\end{equation} 
\end{definition}

The concept of subsolution was \replaced{introduced}{ imposed}  by \cite{Guan1998The,Guan1993Spruck,Hoffman1992Boundary} as a vital tool  to deal with second-order boundary estimates for the Dirichlet problem of Monge-Amp\`ere equation.  Moreover, the perspective of subsolutions has the great advantage of allowing us to relax restrictions on the shape of the boundary in applications to certain geometric problems;   see e.g. \cite{Chen,Guan2002Spruck,GuanP2002The}.

In this paper, we solve the Dirichlet problem under the subsolution assumption.

\begin{theorem}	
	\label{thm1-1}
Let $(\bar M, \omega)$ be a compact Hermitian manifold with smooth boundary. Let $f$  
satisfy  \eqref{elliptic} and 	\eqref{concave}. Assume the %datum
data $\varphi \in C^{\infty}(\partial M)$ and $\psi \in C^{\infty}(\bar{M})$ satisfy~\eqref{nondegenerate} and  %support
admit  a $C^{2}$-admissible subsolution. Then the Dirichlet problem~\eqref{mainequ-Dirichlet} admits a unique smooth admissible solution $u \in C^{\infty}(\bar{M})$.
\end{theorem}

We emphasize in Theorem \ref{thm1-1} the importance of allowing manifolds with boundary of arbitrary geometry,  
assuming  \added{a} subsolution exists.   
This theorem is optimal in the sense that it fails if any of conditions \eqref{elliptic}, \eqref{concave}, \eqref{nondegenerate} and \eqref{subsolution1} is removed.

The main issue  is to  set up first and second-order estimates. 
In order to establish \added{the} first-order estimate,  
we 
employ the blow-up method that  was %employed 
developed by Dinew-Ko{\l}odziej \cite{Dinew2017Kolo}  in the case of  complex $k$-Hessian  equations.   
The  argument is based on %an appropriate 
a Liouville-type theorem and the second-order estimate of the form  	
\begin{equation}
\label{estimate-quantitative}
\begin{aligned} 	
	\sup_{M} |\partial\overline{\partial} u|_\omega\leq  C\Big(1+\sup_M|\nabla u|_\omega^2\Big).
	\end{aligned} \end{equation}  
	Such a second-order  estimate was first established by Hou-Ma-Wu \cite{HouMaWu2010} for complex $k$-Hessian equations on closed K\"ahler manifolds. 
	Their works were  extended by Sz\'ekelyhidi \cite{Gabor} to %general 
	fully nonlinear elliptic  equations satisfying 
	the addition condition \eqref{addistruc}. 
	More recently, the author \cite{yuan1-complex} further develop the argument and drop the extra assumption \eqref{addistruc}.   
	To prove Theorem \ref{thm1-1},
	a specific problem that we have in mind is to 
	establish 
	%derive 
	the boundary estimate of the form  
	\begin{equation}
\label{bdy-sec-estimate-quar1}
\begin{aligned}
	\sup _{\partial M}  |\partial\overline{\partial}u|_\omega \leq   C\Big(1+\sup _{M}|\nabla u|_\omega^{2}\Big).
\end{aligned}
\end{equation}
The quantitative boundary estimate \eqref{bdy-sec-estimate-quar1}  for the Dirichlet problem of the complex Monge-Amp\`ere equation was first established by Chen \cite{Chen} on some product manifolds, and later extended  by Phong-Sturm \cite{Phong-Sturm2010} to  manifolds with holomorphically flat boundary. Subsequently, such restrictions to
\added{the} boundary were dropped by Boucksom \cite{Boucksom2012}, and further extended by Collins-Picard \cite{Collins2019Picard} to complex $k$-Hessian equations. 
More recently,   the author  \cite{yuan1-complex} derived  \eqref{bdy-sec-estimate-quar1} for the Dirichlet problem of general fully nonlinear elliptic equations. 
However, the methods rely  
heavily  
on the unboundedness condition \eqref{unbounded-1}.

In this paper, 
we drop the unboundedness condition and   establish the quantitative boundary estimate.

\begin{theorem}
\label{thm1-bdy} 
Let $(\bar M, \omega)$ and $f$ be as in Theorem~\ref{thm1-1}. Assume that $\varphi \in C^{4}(\partial M)$ and $\psi \in C^{2}(\bar{M})$ satisfy~\eqref{nondegenerate} and support a $C^{2}$-admissible subsolution $\underline{u}$. Then any admissible solution $u \in C^{3}(M) \cap C^{2}(\bar{M})$ to the Dirichlet problem~\eqref{mainequ-Dirichlet} satisfies
\[
\sup _{\partial M}  |\partial\overline{\partial}u|_\omega \leq   C\Big(1+\sup _{M}|\nabla u|_\omega^{2}\Big),
\]
where $C$ is a %uniform 
positive constant depending on  $|\nabla u|_{C^{0}(\partial M)}$, $|\underline{u}|_{C^{2}(\bar{M})}$, $|\psi|_{C^{2}(M)}$, $|\varphi|_{C^{4}(\bar{M})}$, and $\partial M$ up to fourth-order derivatives, as well as other known data under control. %(but not on $\left.\sup _{M}|\nabla u|\Big)$.

\end{theorem}

Next, we consider the deformed Hermtian-Yang-Mills (dHYM) equation
\begin{equation}	\label{dHYM-equ3}
\sum_{j=1}^n \arctan\lambda_j[\chi+\sqrt{-1}\partial\overline{\partial}u]=\theta.
\end{equation} 
We say that  \eqref{dHYM-equ3} is   {\em hypercritical}     if $\theta \in ((n-1)\frac{\pi}{2}, n\frac{\pi}{2})$ and  {\em supercritical}   if $\theta \in ( (n-2)\frac{\pi}{2}, n\frac{\pi}{2})$. 	
Meanwhile, it is called the {\em critical} dHYM equation
if  $\theta=(n-2)\frac{\pi}{2}.$

In recent years, the dHYM equation has drawn substantial interest owing to its profound links with mirror symmetry and the geometry of special Lagrangian submanifolds.
Accordingly, a large body of work has been devoted to this equation; see  \cite{ChenG-2021,Collins-Jacob-Yau2020,Collins-Yau2021,LinCM-2023Adv,LinCM-arXiv23} and the references   therein. Nevertheless, these studies focus exclusively on the closed-manifold setting.
To our knowledge, in the critical phase case
\begin{equation}
	\label{Dirichlet-problem2-critical}
	\sum_{j=1}^n \arctan \lambda_j[\chi+\sqrt{-1}\partial\overline{\partial}u]=(n-2)\frac{\pi}{2}
	\quad \text{in } \bar M, \qquad u=\varphi \quad \text{on } \partial M,
\end{equation}
the corresponding Dirichlet problem has received little attention.
We are thus led to study this problem in the second part of this paper.
We prove 
\begin{theorem}
\label{thm1-dHYM}
Let $(\bar M,\omega)$ be a compact Hermitian manifold with smooth boundary. Let $\varphi\in C^\infty(\partial M)$. Assume the Dirichlet problem \eqref{Dirichlet-problem2-critical} admits a subsolution $\underline{u}\in C^2(\bar M)$. Then the Dirichlet problem has a unique smooth solution $u\in C^\infty(\bar M)$. 
\end{theorem}

%When $n=2$, the critical phase dHYM equation is a Poisson equation.  
%In order to solve \eqref{Dirichlet-problem2-critical}, by the  boundary $C^{2,\alpha}$-estimate (cf.
%\cite{Lian2020Zhang}) without concavity assumption on operators and
%the interior $C^{2,\alpha}$-estimate   for a fully nonlinear elliptic equation with convex level set (\cite{Caffarelli2000Yuan}),
%%or more generally \eqref{main-equ2-Hessian}, 
%it is necessary   to establish the complex Hessian estimate \eqref{Hessian-estimate1}.
%Similar to Theorem \ref{thm1-bdy}, the main issue is to derive \eqref{bdy-sec-estimate-quar1}.
%The proof is fairly different,  due to the lack of the concavity of
%critical phase dHYM operator.  
%Fortunately,  by  \cite{YuanY2006PAMS}  $\partial\Gamma^\theta$ is convex for $\theta =(n-2)\frac{\pi}{2}$. 
%The convexity of level sets is used in place of the concavity of the operator, a strategy that has also played a crucial role in the regularity theory of the real special Lagrangian equation with phase $|\theta| < (n-2)\frac{\pi}{2}$. Indeed, $C^{1,\alpha}$-singular solutions exist (Nadirashvili-Vl\u{a}du\c{t} \cite{Nadirashvili2013Vluaduct}; Wang-Yuan \cite{Wang2013Yuan}),
% and Lipschitz singular solutions were constructed by Mooney-Savin \cite{Mooney2024Savin}.
%With these estimates in hand, the blow-up argument of Fu-Yau-Zhang \cite{Fu-Yau-Zhang2-2026} can be adapted to the boundary setting, yielding the full gradient estimate and the existence of  solutions to the Dirichlet problem for the critical phase dHYM equation.

When $n=2$, the critical phase dHYM equation reduces to a Poisson equation.
In order to solve \eqref{Dirichlet-problem2-critical}, by the boundary $C^{2,\alpha}$-estimate (cf.\ \cite{Lian2020Zhang}) without any concavity assumption on the operators and the interior $C^{2,\alpha}$-estimate for fully nonlinear elliptic equations with convex level sets (\cite{Caffarelli2000Yuan}),
%or more generally \eqref{main-equ2-Hessian},
it is necessary to establish the complex Hessian estimate \eqref{Hessian-estimate1}.
As in Theorem~\ref{thm1-bdy}, the main issue is to derive \eqref{bdy-sec-estimate-quar1}.
The proof is different, owing to the lack of concavity of the critical phase dHYM operator.
Fortunately, by \cite{YuanY2006PAMS}, $\partial\Gamma^\theta$ is convex for $\theta=(n-2)\frac{\pi}{2}$.
The convexity of level sets is used in place of the concavity of the operator, a strategy that has also played a crucial role in the regularity theory of the real special Lagrangian equation with phase $|\theta| < (n-2)\frac{\pi}{2}$. Indeed, $C^{1,\alpha}$-singular solutions exist (see   \cite{Nadirashvili2013Vluaduct,Wang2013Yuan}), and Lipschitz singular solutions were constructed by Mooney-Savin \cite{Mooney2024Savin}.
With these estimates in hand, we can adapt the blow-up argument of Fu-Yau-Zhang \cite{Fu-Yau-Zhang2-2026} to derive the  gradient estimate for the Dirichlet problem of the critical phase dHYM equation. 

The paper is organized as follows. In Section \ref{sec-preliminaries} we present the notation and a key lemma. 
We derive the quantitative boundary estimate in Sections    \ref{sec1-Bdy-setup}  and \ref{sec2-Bdy-proof}.   In Section \ref{sec5-dHYM}, we solve the Dirichlet problem for 
the dHYM equation with critical or supercritical phase.

\section{Preliminaries}
\label{sec-preliminaries}

%\subsection{Notation}

 \subsection{Notation} 
Unless otherwise specified, we use the following notation throughout:
\begin{itemize}
\item   $\vec{\bf 1}=(1,1,\cdots,1)\in \mathbb{R}^n$, 
\, $\vec{\bf 1}_{n-1}=(1,\cdots,1)\in \mathbb{R}^{n-1}$.
\item 
$\bm{I}_k$ denotes the $k\times k$ identity matrix.
\item  For $\varsigma\in (\sup_{\partial\Gamma}f,\sup_\Gamma f)$, we denote
$ \Gamma^\varsigma=\{\lambda\in\Gamma: f(\lambda)>\varsigma\},$ 
$\partial\Gamma^\varsigma=\{\lambda\in\Gamma: f(\lambda)=\varsigma\},$ 
and
$\bar \Gamma^\varsigma=\Gamma^\varsigma\cup\partial\Gamma^\varsigma.$ 

%\item %Let $\Gamma_\infty$ be the projection of $\Gamma$ to the subspace of former $n-1$ subscripts. Namely, $\Big(\lambda_{1}, \cdots, \lambda_{n-1}\Big)\in \Gamma_\infty$ if and only if there is $\lambda_n>0$ such that $\Big(\lambda_{1}, \cdots, \lambda_{n-1}, \lambda_{n}\Big) \in \Gamma$.
%$\Gamma_\infty$ denotes the projection of $\Gamma$ to the subspace of former $n-1$ subscripts. Namely, $\Big(\lambda_{1}, \cdots, \lambda_{n-1}\Big)\in \Gamma_\infty$ if and only if there is $\lambda_n>0$ such that $\Big(\lambda_{1}, \cdots, \lambda_{n-1}, \lambda_{n}\Big) \in \Gamma$.

  \item $\Gamma_\infty=\{(\lambda_{1}, \cdots, \lambda_{n-1}): (\lambda_{1}, \cdots, \lambda_{n-1},R) \in\Gamma\mbox{ for some } R>0\}.$
  
  \item $\delta_{\psi,f}=\inf_M \psi-\sup_{\partial\Gamma}f.$

\item Denote by $\sigma(z)$  the distance  from $z$ to $\partial M$ with respect to $\omega$.

\item Given a $C^2$ function $v$, %for simplicity
we denote $\mathfrak{g}[v]\equiv \chi+\sqrt{-1}\partial\overline{\partial} v.$   
In particular,
we write 
$\mathfrak{g}=\mathfrak{g}[u]$ and $\mathfrak{\underline{g}}= 
\mathfrak{g} [\underline{u}]$ for the solution $u$ and the subsolution $\underline{u}$, respectively. 
%
%\item 
In addition, denote
$  
\lambda=\lambda (\mathfrak{g})$ 
and 
$\underline{\lambda}=\lambda (\mathfrak{\underline{g}}). $

\item 
In  local coordinates $z=(z^1,\cdots,z^n)$, $z^i=x^i+\sqrt{-1}y^i$
\begin{align*} 
	\mathfrak{g}
	= \sqrt{-1}\mathfrak{g}_{i\bar j}
	\, \mathrm{d} z^i\wedge \mathrm{d}\bar z^j,  \quad
	\mathfrak{\underline{g}} 
	= 
	\sqrt{-1}\mathfrak{\underline{g}}_{i\bar j}\, \mathrm{d}z^i\wedge \mathrm{d}\bar z^j.  
\end{align*} 

%\item $F^{i\bar j}=\frac{\partial F(\mathfrak{g})}{\partial \mathfrak{g}_{i\bar j}}$. 

%We use the notation
%	\begin{equation}		\begin{aligned}			\mathfrak{g}_{i\bar j k} =\nabla_k \mathfrak{g}_{i\bar j}, \, 	\mathfrak{g}_{i\bar j \bar k} =\nabla_{\bar k} \mathfrak{g}_{i\bar j}, \,			\mathfrak{g}_{i\bar j k\bar l} =\nabla_{\bar l} \nabla_{k} \mathfrak{g}_{i\bar j}, \, 		\chi_{i\bar j k} =\nabla_k \chi_{i\bar j}, \, 	\chi_{i\bar j \bar k} =\nabla_{\bar k} \chi_{i\bar j}.		\end{aligned}	\end{equation} 

\item  In the computation, we use derivatives with respect to the Chern connection $\nabla$ of $\omega$,
%In local coordinates $z=(z^1,\cdots, z^{n})$,
and write
$\partial_{i}=\frac{\partial}{\partial z^{i}}$, 
$\overline{\partial}_{i}=\frac{\partial}{\partial \bar z^{i}}$,
$\nabla_{i}=\nabla_{\frac{\partial}{\partial z^{i}}}$,
$\nabla_{\bar i}=\nabla_{\frac{\partial}{\partial \bar z^{i}}}$,  $\nabla_{x^i}=\nabla_{\frac{\partial}{\partial x^i}}$,  $\nabla_{y^i}=\nabla_{\frac{\partial}{\partial y^i}}$, $\nabla_{t^k}=\nabla_{\frac{\partial}{\partial t^k}}$.
Given a function $v$,  we denote
\begin{equation} \label{formula-1}\begin{aligned}
		v_i= 
		\partial_i v,  
		\mbox{  } v_{\bar i}= 
		\partial_{\bar i} v,  
		\, v_{x^i}=\nabla_{x^i} v, \,  v_{y^i}=\nabla_{y^i} v, \,
		%v_{t^k}=\nabla_{t^k} v, \, 	
		v_{t^kt^l}=\nabla_{t^l}\nabla_{t^k} v,
		\, 
		v_{i\bar j}=  
		%\nabla_{\bar j}\nabla_{i} v=
		\partial_i\overline{\partial}_j v, 
		%		\,
		%		v_{ij}=
		%		%	\nabla_{j}\nabla_{i} v =
		%		\partial_j \partial_i v -\Gamma^k_{ji}v_k,    
		%		v_{i\bar j k} 
		%		 =   \partial_k v_{i\bar j} -\Gamma_{ki}^l v_{l\bar j},  \cdots, \mbox{etc.},  
\end{aligned}\end{equation}
where $\Gamma_{ij}^k$ are the Christoffel symbols
defined  by 
$\nabla_{\frac{\partial}{\partial z^i}} \frac{\partial}{\partial z^j}=\Gamma_{ij}^k \frac{\partial}{\partial z^k}.$  
\end{itemize}
%Throughout this paper, without specific clarification, for any $(1,1)$-real form $\tilde{\chi}$ we denote $\lambda(\tilde{\chi})=\lambda(\omega^{-1}\tilde{\chi}).$ 
%Also,  assume that %$\sup_M\psi<\sup_\Gamma f$ and  the boundary data $\varphi$ can be extended to a $C^{2,1}$  function %on $\bar{M}$.
%on a neighborhood of $\partial M$. (For simplicity, we still denote it by $\varphi$).   

Throughout Sections  \ref{sec1-Bdy-setup},  \ref{sec2-Bdy-proof} and \ref{sec5-dHYM}, 
without specific clarification, 
the Greek letters $\alpha, \beta$ run from $1$ to $n-1$.

\vspace{-2mm}
 \subsection{A quantitative lemma}

One of \added{the} key ingredients for the quantitative boundary estimate
for double normal derivative is how to 
\replaced{keep track of}{ follow the track of} 
%the behavior of  
the eigenvalues of %the matrix
$\big(\mathfrak{g}_{i\bar j}\big)$
%$\Big(\mathfrak{g}(\xi_i, J\bar \xi_j)\Big)$
as $\mathfrak{g}_{n\bar n}$
%We set up the quantitative lemma to follow  the track  of the behavior of  the eigenvalues  as $|\mathrm{{\bf a}}|$ 
tends to infinity. 
To this end, in \cite{yuan1-complex} we propose the following lemma.    

\begin{lemma} 
[{\cite[Lemma 3.12]{yuan1-complex}}]
\label{yuan's-quantitative-lemma}
Let $\bm{A}$ be an $n\times n$ Hermitian matrix
\begin{equation}\label{matrix3}\begin{pmatrix}
		d_1&&  &&a_{1}\\ &d_2&& &a_2\\&&\ddots&&\vdots \\ && &  d_{n-1}& a_{n-1}\\
		\bar a_1&\bar a_2&\cdots& \bar a_{n-1}& \mathrm{{\bf a}} \nonumber
\end{pmatrix}\end{equation}
with $d_1,\cdots, d_{n-1}, a_1,\cdots, a_{n-1}$ fixed, and with $\mathrm{{\bf a}}$ variable.
Denote  by $\lambda=(\lambda_1,\cdots, \lambda_n)$ the eigenvalues of  $\bm{A}$.
%With the same notation in Lemma \ref{refinement3}.
Fix a positive constant $\epsilon$.
Suppose that  the parameter $\mathrm{{\bf a}}$ %in $A$ 
satisfies the quadratic
growth condition  
\begin{equation}
	\label{guanjian1-yuan}
	\begin{aligned}
		\mathrm{{\bf a}}\geq  \frac{2n-3}{\epsilon}\sum_{i=1}^{n-1}|a_i|^2 +(n-1)\sum_{i=1}^{n-1} |d_i|+ \frac{(n-2)\epsilon}{2n-3}. 
	\end{aligned}
\end{equation}
%where  $\epsilon$ is a positive constant.
% \begin{equation}
	%a \geq  \frac{2}{\epsilon}\sum_{i=1}^{n-1}|a_i|^2 +(n-1)\sum_{i=1}^{n-1} |d_i|+n \epsilon. \nonumber
	% \end{equation}
Then the eigenvalues %(possibly with an order)
%(with an appropriate order)
(possibly with a proper permutation)
behave like
%	\begin{equation}
	%		\begin{aligned}
		%			d_{\alpha}-\epsilon 	\,& < 
		%			\lambda_{\alpha} < d_{\alpha}+\epsilon, \mbox{  } \forall 1\leq  \alpha\leq  n-1, \\ \nonumber
		%			%	\end{aligned}	\end{equation}
%			%\begin{equation}\begin{aligned}
%			\,& 	\mathrm{{\bf a}} \leq  \lambda_{n}
%			< \mathrm{{\bf a}}+(n-1)\epsilon. %\nonumber
%		\end{aligned}
%	\end{equation}
\begin{gather*} 
d_{\alpha}-\epsilon 	  
< 
\lambda_{\alpha}
 < d_{\alpha}+\epsilon, \quad \forall 1\leq  \alpha\leq  n-1, \\  
\mathrm{{\bf a}} \leq  \lambda_{n}
< \mathrm{{\bf a}}+(n-1)\epsilon.  
\end{gather*}
\end{lemma}

\section{Quantitative boundary estimate: Set-up}
\label{sec1-Bdy-setup}

As above, let $\sigma(z)$ be the distance  from $z$ to $\partial M$ with respect to $\omega$.  
Denote 
\begin{equation} 
	\label{M-delta}	
	\begin{aligned} 		
		M_\delta\equiv\{z\in M: \sigma(z)<\delta\}.	\end{aligned} 
\end{equation} 
%$$	M_\delta\equiv\{z\in M: \sigma(z)<\delta\}.$$ 
%Note that $\sigma$ is smooth in $M_{\delta_0}$ for some $\delta_0>0$. 
Fix $z_0\in \partial M$.  
We choose local %holomorphic
complex coordinates  with origin at $z_0$
%\eqref{goodcoordinate1}
\begin{equation}
	\label{goodcoordinate1}
	\begin{aligned}
		(z^1,\cdots, z^n), \mbox{  } z^i=x^i+\sqrt{-1}y^i 
	\end{aligned}
\end{equation}
in a neighborhood which we assume to be contained in
$M_\delta$, %defined in \eqref{M-delta}
such that at the origin $z_0$ $(z=0)$,
$g_{i\bar j}(0)=\delta_{ij}$, $\frac{\partial}{\partial x^{n}} $ is the interior normal to $\partial M$. 
(Here and in what follows we identify the boundary point  $z_0$ with $z=0$.) 
For convenience 
we set
%As in \eqref{t-coordinate} we set
\begin{equation}
	\label{t-coordinate}
	\begin{aligned}
		t^{2\alpha-1}=x^{\alpha}, \ t^{2\alpha}=y^{\alpha},\ 1\leq  \alpha\leq  n-1;\ t^{2n-1}=y^{n},\ t^{2n}=x^{n}. % \nonumber
	\end{aligned}
\end{equation}
% Also,  assume that %$\sup_M\psi<\sup_\Gamma f$ and 
% the boundary data $\varphi$ can be extended to a $C^{3}$  function %on $\bar{M}$.
%on a neighborhood of $\partial M$. (For simplicity, we still denote it by $\varphi$).  
%Throughout this section and Sections \ref{sec2-Bdy-proof}-\ref{sec5-dHYM}, without specific clarification, the Greek letters $\alpha, \beta$ run from $1$ to $n-1$. 

In the computation, we use the notation  in  \eqref{formula-1}.
Also we denote
\begin{equation}
	\label{def-Omega-delta}
	\begin{aligned}		
		\Omega_{\delta}\equiv\{z\in M: |z|<\delta\}.	
\end{aligned} \end{equation}

The proof of Theorem \ref{thm1-bdy} 
is based on the following two propositions:

\begin{proposition}
	\label{proposition-quar-yuan2}
	Suppose %\eqref{elliptic}, 
	$f$ satisfies  \eqref{elliptic},	\eqref{concave} and  \eqref{nondegenerate}.
	Assume that the Dirichlet problem \eqref{mainequ-Dirichlet} admits a $C^2$-{\em admissible} subsolution $\underline{u}$. 
	Let $u\in  C^{2}(\bar M)$ be an \textit{admissible} solution  to the Dirichlet problem. Then
	\begin{equation}
		%\label{yuan-prop1}
		\begin{aligned}
			\mathfrak{g}_{n\bar n}(z_0)
			\leq   C\Big(1 +  \sum_{\alpha=1}^{n-1} |\mathfrak{g}_{\alpha\bar n}(z_0)|^2\Big),  \,\,\forall z_0\in\partial M.  \nonumber
		\end{aligned}
	\end{equation}
	Here the constant $C$ depends on  
	$|u|_{C^0(\bar M)}$,    	
	$|\nabla u|_{C^0(\partial M)}$,
	$|\underline{u}|_{C^{2}(\bar M)}$, 
	   $|\psi|_{C^{2}(\bar M)}$,
	$|\varphi|_{C^{4}(\bar M)}$ and  $\partial M$ up to fourth-order derivatives, 
	and other known data
	(but not on $\sup_{M}|\nabla u|$). 
	
\end{proposition}

\begin{proposition}
	[\cite{yuan1-complex}]
	\label{mix-general}

	Assume  \eqref{elliptic}, \eqref{concave} and  \eqref{nondegenerate}  hold. 
	Suppose that the Dirichlet problem \eqref{mainequ-Dirichlet} admits an {\em admissible} subsolution $\underline{u}\in C^2(\bar M)$. 
	Then 
	for any admissible solution $u\in C^3(M)\cap C^2(\bar M)$ to the  Dirichlet problem,  we have
	\begin{equation}
		\label{quanti-mix-derivative-00} 
		|\mathfrak{g}_{\alpha \bar n}(z_0)|\leq  C\Big(1+\sup_{M}|\nabla u|\Big)\, \mbox{ for any } z_0\in\partial M,  \nonumber
	\end{equation}
	where $C$ is a positive constant depending on $|\varphi|_{C^{3}(\bar M)}$, 
	$|\psi|_{C^1(M)}$, $|\nabla u|_{C^0(\partial M)}$, 
	$|\underline{u}|_{C^{2}(\bar M)}$,  
	$\partial M$ up to third-order derivatives
	and other known data (but neither on $(\delta_{\psi,f})^{-1}$ nor on $\sup_{M}|\nabla u|$).
\end{proposition}

Proposition \ref{mix-general} was proved in \cite{yuan1-complex}, while Proposition \ref{proposition-quar-yuan2} was also proved under the unboundedness condition \eqref{unbounded-1}. In this paper, we remove   \eqref{unbounded-1}.

\subsection{$C^0$-estimate and boundary gradient estimate}

Now we derive  $C^0$-estimate  and  boundary gradient  estimates.
% and the boundary estimates for pure tangential derivatives.
% Let $\underline{u}$ be an admissible subsolution.
Let $\check{u}$ be the solution to 
\begin{equation}
	\label{supersolution-1}
	\begin{aligned}
		\,& \Delta \check{u} + \operatorname{tr}_\omega(\chi)=0 \mbox{ in } M,   \,& \check{u}=\varphi \mbox{ on } \partial M.
		\nonumber
	\end{aligned}
\end{equation}
% When $\partial M\in C^{2,\alpha}$, 
%$\partial M$ is sufficiently smooth 
%The existence of $\check{u}$ follows from standard theory of elliptic equations of second order.
% In particular, if $\partial M\in C^{2,\alpha}$ $(0<\alpha<1)$, $\check{u}\in C^\infty(M)\cap C^{2,\alpha}(\bar M)$. 
%Such $\check{u}$ is a supersolution of  \eqref{mainequ-Dirichlet}.
%By the maximum principle, %and boundary value condition,  
%one derives
 Since $u=\varphi= \underline{u}=\check{u}$ on $\partial M$, we can derive
\begin{equation} 
	\begin{aligned} 
		\underline{u}\leq  u\leq  \check{u} \quad  \mbox{ in } M, 	 
	\end{aligned}
\end{equation}	
\begin{equation}
	\label{key-14-yuan3}
	\begin{aligned}
		\underline{u}_{x^n}(0) \leq  u_{x^n}(0) \leq  \check{u}_{x^n}(0), \,\, u_\beta(0)=\varphi_\beta(0)=\underline{u}_\beta(0),
		% \,\, \textrm{ for } \,\, 1\leq \beta\leq  n-1,   
	\end{aligned}
\end{equation}
 %Since $u=\varphi= \underline{u}$ on $\partial M$, we can derive  
\begin{equation} 
	\label{yuan3-buchong5}
	\begin{aligned}
		% \,&  u_\alpha(0)=\underline{u}_\alpha(0), \,&
		u_{\alpha\bar\beta}(0)=\underline{u}_{\alpha\bar\beta}(0)+(u-\underline{u})_{x^n}(0)\sigma_{\alpha\bar\beta}(0).
	\end{aligned}
\end{equation} 
%\begin{equation}	
%	\label{ineq2-bdy}	
%	\begin{aligned}		
%		|u_{t^k t^l}(0)|\leq  C \quad  \mbox{ for } k, l<2n,	\end{aligned} 
%\end{equation} 
%where $C$ depends on $\sup_{\partial M}|\nabla (u-\varphi)|$ and the geometric quantities of $\partial M$. 

This simply gives the following lemma.
\begin{lemma}
	\label{lemma-c0-bc1}
	There is a uniform positive constant $C$ such that 
	\begin{equation}
		% \label{key-14-yuan3}
		\begin{aligned}
			\sup_M |u|+\sup_{\partial M} |\nabla u| \leq  C.
			\nonumber
		\end{aligned}
	\end{equation}
\end{lemma}

\subsection{Proof strategy for the double normal boundary estimate}
\label{subsec72}

%Denote  	$\omega'=\omega|_{T_{\partial M}\cap JT_{\partial M}}$, $\chi'=\chi|_{T_{\partial M}\cap JT_{\partial M}}$, $\mathfrak{g}'=\mathfrak{g}|_{T_{\partial M}\cap JT_{\partial M}}$,
%and  $\underline{\mathfrak{g}}'=\underline{\mathfrak{g}}|_{T_{\partial M}\cap JT_{\partial M}}$. 
%Also we denote
%\begin{equation} 	\label{yuan3-buchong7-1} 
%	\begin{aligned} 	
%	 {\lambda}'=( {\lambda}'_1,\cdots, {\lambda}'_{n-1}) 	\equiv  \lambda_{\omega'}( \mathfrak{g}'),
%	 \quad 
%		\underline{\lambda}'=(\underline{\lambda}'_1,\cdots, \underline{\lambda}'_{n-1}) 	\equiv  \lambda_{\omega'}( \underline{\mathfrak{g}}').
%	\end{aligned}
%\end{equation}  

We consider only a fixed boundary point $z_0\in \partial M$, and choose  local %holomorphic
complex coordinates \eqref{goodcoordinate1} with the origin at $z_0$.
For the real $(1,1)$-form $\Omega=\sqrt{-1} \Omega_{i\bar j} 	\, 
\mathrm{d}z^i\wedge \mathrm{d}\bar z^j$, we denote
\begin{equation}
	\Omega' =\sqrt{-1} \, \Omega_{\alpha\bar \beta} 	
	\, 
	\mathrm{d}z^\alpha\wedge \mathrm{d}\bar z^\beta.
\end{equation}
Henceforth, $\lambda'(\Omega')=\lambda_{\omega'}(\Omega')$ denotes 
the eigenvalues of $\Omega'$ with respect to $\omega'$. 
In particular, 
\begin{equation} 
	\label{yuan3-buchong6} 
	\begin{aligned} 
		{\lambda}'=
		({\lambda}'_1,\cdots,{\lambda}'_{n-1})
	 =\lambda'(\mathfrak{g}'),
		%=\lambda'( {\mathfrak{g}}_{\alpha\bar\beta}),	
		%= \lambda_{\omega'}(  {\mathfrak{g}}_{\alpha\bar\beta}),
		\quad  
		\underline{\lambda}'
		= (\underline{\lambda}'_1,\cdots,\underline{\lambda}'_{n-1})
		 =\lambda'(\underline{\mathfrak{g}}').
		%=\lambda'( \underline{\mathfrak{g}}_{\alpha\bar\beta}).	
		%= \lambda_{\omega'}( \underline{\mathfrak{g}}_{\alpha\bar\beta}).
	\end{aligned}
\end{equation}

By an argument of the previous work \cite{yuan1-complex}, it suffices to find some uniform positive   constants $\varepsilon_1$ and $R_{1}$ such that, at $z_0$,
\begin{equation}
	\label{key0}
	 \begin{aligned} 
	 	%(\lambda'-\varepsilon_1 \vec{\bf 1}_{n-1},R_1)\in \Gamma^{\psi(z_0)} 
	 	f(\lambda'-\varepsilon_1 \vec{\bf 1}_{n-1},R_1)>\psi(z_0).
	 	%\quad \textrm{ at } z_0.
	 \end{aligned}
\end{equation}
To this end, we begin with the subsolution and employ a deformation argument.
For the subsolution $\underline{u}$, we have uniform positive constants  $\epsilon_0$ and $R_0$ such that
\begin{equation}
	\label{key1}
	\begin{aligned}	
		f(\underline{\lambda}'-\epsilon_0\vec{\bf 1}_{n-1},R_0) > \psi(z_0)+ \epsilon_0, 
		\,\,
		\textrm{ i.e., }
		\,\, 
(\underline{\lambda}'-\epsilon_0\vec{\bf 1}_{n-1},R_0)\in\Gamma^{\psi(z_0)+\epsilon_0}.
	\end{aligned}
\end{equation} 
We then employ a suitable supporting-plane method to determine when the deformation should stop, and hence obtain a positive lower bound for $\varepsilon_1$ in \eqref{key0}.

We now elaborate on this argument.   
Let $\epsilon_0$ and $R_0$ be as in \eqref{key1}.
Denote 
\begin{equation}
	\label{def1-eta}
	\eta=(u-\underline{u})_{x^n}(0),
	\end{equation}
	and
\begin{equation}
	\label{A_t}
	\begin{aligned}
		A_t=\sqrt{-1} 
		\,
		\Big[ \underline{\mathfrak{g}}_{\alpha\bar\beta}+ \frac{\eta}{t}\sigma_{\alpha\bar\beta}\Big]
		\, 
		\mathrm{d}z^\alpha\wedge \mathrm{d}\bar z^\beta.
	\end{aligned}
\end{equation} 
Clearly, at $z_0$, $(A_{1})_{\alpha\bar\beta}=\mathfrak{g}_{\alpha\bar\beta}$ and $(A_{\infty})_{\alpha\bar\beta}=\underline{\mathfrak{g}}_{\alpha\bar\beta}$.  
At $z_0$,  by \eqref{yuan3-buchong5} we have  
\begin{equation}
	\label{410-buchong}
	\begin{aligned}
		\mathfrak{g}_{\alpha\bar\beta}-(1-t)\epsilon_0\bm{I}_{n-1} 
		= (1-t)(\underline{\mathfrak{g}}_{\alpha\bar\beta}-\epsilon_0\bm{I}_{n-1})
		+t(A_{t})_{\alpha\bar\beta}.
	\end{aligned}
\end{equation}   
Our deformation is carried out along the path given by \eqref{410-buchong}.

Fix $R\geq R_0$. 
Let $t_R$ be the first value of $t$
as we decrease $t$ from $+\infty$ to $\frac{1}{2}$ such that
$(\lambda'(A_{t_R}),R)\in \partial\Gamma^{\psi(z_0)}$, i.e.,
\begin{equation}
	\label{def1-tR} 
	f(\lambda'(A_{t_R}),R)=\psi(z_0). 
\end{equation}
If no such $t$ exists, we adopt the convention $t_R=\frac{1}{2}$.
Pick a   positive constant $T$ such that $ \sup_{\partial M} \big(|\nabla(u-\underline{u})|\cdot | \partial\overline{\partial}\sigma| \big) <\epsilon_0 T$. Then 
\begin{equation}
	\label{def1-T}
	\frac{1}{2}\leq t_R\leq T, \quad \textrm{ independently of } R. 
\end{equation} 
Notice that at this stage we do not know whether $t_R<1$.
We prove that

\begin{lemma}\label{lemma1-tR} 
	There exist  uniform positive constants  $\epsilon_1$ and $R_1$ with $R_1\geq R_0$,
	depending only on the data under control, such that
	\[
	1-t_{R_1}\geq \epsilon_1.
	\]
\end{lemma}

\subsection{Set-up}

Fix   
 $z_0\in \partial M$ and $R\geq R_0$. We choose  local %holomorphic
complex coordinates \eqref{goodcoordinate1} with the origin at $z_0$.  
For simplicity, we write $\psi_0=\psi(z_0)$ and 
\begin{equation}
	\label{def1-tilde-lambda}
	\begin{aligned}
		\widetilde{\lambda}'
		=(\widetilde{\lambda}'_1,\ldots,\widetilde{\lambda}'_{n-1})
		=\lambda'(A_{t_R})
		\,\,
		\textrm{ and } 
		\,\,
		\widehat{\lambda}=(\widetilde{\lambda}', R).
	\end{aligned}
\end{equation}
We may assume that $A_{t_R}$ is diagonal at the origin, with
\[
\widetilde{\lambda}'_1\leq\cdots\leq
\widetilde{\lambda}'_{n-1}.
\] 

Without loss of generality, we assume
$
t_R>\frac{1}{2}.
$
In this case, from the definition of $t_R$, 
\begin{equation}
	\label{def1-t-R}
	\begin{aligned}
		f(\lambda'(A_{t_R}),R)=\psi_0, 
		\,\,
		\textrm{ and }
		\,\,
		f(\lambda'(A_{t}),R)>\psi_0  
		\textrm{ for all } t>t_R. 
	\end{aligned}
\end{equation}
Namely, 
$\widehat{\lambda}=(\lambda'(A_{t_R}),R)\in \partial\Gamma^{\psi_0}$, 
and 
$
(\lambda'(A_{t}),R)\in \Gamma^{\psi_0} $
for all $ t>t_R. $

By the concavity of $f$,   
for any $(\mu',r)\in\Gamma^\varsigma$,
\begin{equation}
	\label{def1-support-plane}
	\begin{aligned}
		\sum_{\alpha=1}^{n-1}
		f_\alpha(\widehat{\lambda})
		(\mu'_\alpha-\widetilde{\lambda}'_\alpha)
		+f_n(\widehat{\lambda})(r-R)
		+\psi_0
		-\varsigma
		\geq f(\mu',r)-\varsigma>0.
	\end{aligned}
\end{equation} 
Inspired by the idea of supporting plane strategy of
Caffarelli-Nirenberg-Spruck \cite{CNS3}, we consider the hyperplane in $\mathbb{R}^{n+1}$
\[
\sum_{\alpha=1}^{n-1}
f_\alpha(\widehat{\lambda})
(\mu'_\alpha-\widetilde{\lambda}'_\alpha)
+f_n(\widehat{\lambda})(r-R)- (\varsigma-\psi_0)=0.
\]
This is a supporting plane of  the following open convex set $\mathcal{P}$ at
$(\widehat{\lambda}, \psi_0)=(\widetilde{\lambda}', R,\psi_0)$, 
where
\begin{equation}\label{def1-P}
	\mathcal{P}=\Big\{
	(\lambda,\varsigma)\in\Gamma\times (\sup_{\partial\Gamma}f,\sup_\Gamma f):
	\lambda\in\Gamma^\varsigma
	\Big\}. \nonumber 
\end{equation} 
This is in contrast to the supporting plane of
the cone $\Gamma_\infty$ considered in \cite{CNS3}.

In what follows, we  make use of
\eqref{def1-support-plane} on the hyperplane with $r=R$.
For simplicity, we set
\begin{equation}\label{def1-mu}
	\begin{aligned}
		\mu_\alpha
		=\frac{f_\alpha(\widehat{\lambda})}
		{1+\displaystyle\sum_{\beta=1}^{n-1}
			f_\beta(\widehat{\lambda})} 
		\,
		\textrm{ for } 1\leq\alpha\leq n-1,
		\quad 
		a =\frac{1}
		{1+\displaystyle\sum_{\beta=1}^{n-1}
			f_\beta(\widehat{\lambda})},
	\end{aligned}
\end{equation}
and 
\begin{equation}
	\label{def1-b}	
	\begin{aligned}
b=\sum_{\alpha=1}^{n-1}
\mu_\alpha\widetilde{\lambda}'_\alpha-a\psi_0.	
\end{aligned}
\end{equation} 
Since
$\widetilde{\lambda}'_1\leq\cdots\leq
\widetilde{\lambda}'_{n-1}$, by the  
concavity and symmetry of $f$, we have
\begin{equation}
	\label{def1-mu-order}
	\mu_1\geq\cdots\geq\mu_{n-1}>0,\quad
	a>0,\quad
	\sum_{\alpha=1}^{n-1}\mu_\alpha+a=1.
\end{equation}  
Then \eqref{def1-support-plane} yields
\begin{equation}
	\label{def1-support-plane2}
	\begin{aligned}
		\sum_{\alpha=1}^{n-1}\mu_\alpha\mu'_\alpha
		>a\varsigma+b,
		\quad\forall\,(\mu',R)\in \Gamma^\varsigma. 
	\end{aligned}
\end{equation} 

By \eqref{key1}, we know
\[
(\underline{\lambda}'-\epsilon_0\vec{\bf 1}_{n-1},R)
\in\Gamma^{\psi_0+\epsilon_0}.
\]
Together with \eqref{def1-support-plane2} and 
the identity $\sum_{\alpha=1}^{n-1}\mu_\alpha+a=1$ from \eqref{def1-mu-order}, we get
\[
\sum_{\alpha=1}^{n-1}
\mu_\alpha \underline{\lambda}'_\alpha
> a \psi_0+b+ \epsilon_0.
\] 
Assume  
$\underline{\lambda}'_1\leq\cdots\leq
\underline{\lambda}'_{n-1}$. 
Then we can apply \cite[Lemma 6.2]{CNS3}  to derive
\begin{equation}
	\label{key3-estimate-mulambda}
	\sum_{\alpha=1}^{n-1}
	\mu_\alpha\underline{\mathfrak g}_{\alpha\bar\alpha}
	\geq
	\sum_{\alpha=1}^{n-1}
	\mu_\alpha\underline{\lambda}'_\alpha
	> a\psi_0+b+\epsilon_0.
\end{equation}

On the other hand, since $(A_{t_R})_{\alpha\bar\beta}$ is diagonal
at the origin, from  \eqref{def1-b}, \eqref{A_t} and
\eqref{key3-estimate-mulambda}, we obtain
\begin{equation}\label{def1-key4}
	\begin{aligned}
		a\psi_0+b
		=\sum_{\alpha=1}^{n-1}
		\mu_\alpha\widetilde{\lambda}'_\alpha 
		&=\sum_{\alpha=1}^{n-1}
		\mu_\alpha\underline{\mathfrak g}_{\alpha\bar\alpha}
		+\frac{\eta}{t_R}
		\sum_{\alpha=1}^{n-1}
		\mu_\alpha\sigma_{\alpha\bar\alpha}\\
		&> 
		a\psi_0+b+\epsilon_0
		+\frac{\eta}{t_R}
		\sum_{\alpha=1}^{n-1}
		\mu_\alpha\sigma_{\alpha\bar\alpha}.
	\end{aligned}
\end{equation}
It follows that $\eta>0$ and
\begin{equation}\label{def1-key5}
	-\sum_{\alpha=1}^{n-1}
	\mu_\alpha\sigma_{\alpha\bar\alpha}
	>
	\frac{t_R\epsilon_0}{\eta}
	\geq\frac{\epsilon_0}{1+2\sup_{\partial M}|\nabla(u-\underline{u})|}
	=:a_1>0.
\end{equation} 
We emphasize that the positive constant $a_1$ in \eqref{def1-key5} 
is independent of $R$.

\section{Proof of Theorem \ref{thm1-bdy}} 
\label{sec2-Bdy-proof}

\subsection{Proof of Lemma \ref{lemma1-tR}}
\label{subsec-4-1}

 Fix $z_0\in\partial M$. We choose  local %holomorphic
complex coordinates   \eqref{goodcoordinate1} with the origin at $z_0$.
Let $\Omega_\delta$ be as in \eqref{def-Omega-delta}.
In what follows, all the
computations will be carried out in $\Omega_\delta$, where
$\delta>0$ is a sufficiently small uniform constant to be
determined. 
Let $\eta=(u-\underline{u})_{x^n}(0)$ be as in \eqref{def1-eta}.
For simplicity, we set
\begin{equation}
	\label{def1-underline-eta}
	\underline{\eta}
	=(\underline{u}-\varphi)_{x^n}(0).
\end{equation}
Since $\underline{u}=\varphi$ on $\partial M$, we have
\begin{equation}\label{def1-subsolution-pure-tangential}
	\underline{u}_{\alpha\bar\beta}(0)
	=\varphi_{\alpha\bar\beta}(0)
	+\underline{\eta}\sigma_{\alpha\bar\beta}(0).
\end{equation}

On $\bar\Omega_\delta$, we take
\begin{equation}
	\label{def1-d}
	d(z)=\sigma(z)+\tau|z|^2,
\end{equation}
where $\tau$ is a small positive constant to be determined.   Let $l_i$ be complex constants to be determined in \eqref{chosen-1}, and let
\begin{equation}\
	\label{def1-barrier-l}
	\begin{aligned}
		l(z)=\sum_{i=1}^n(l_i z^i+\bar l_i\bar z^i).
	\end{aligned}
\end{equation}
Take 
\begin{equation}
	\label{def1-barrier-w}
	\begin{aligned}
		w(z)=\varphi(z)
		+\big(\underline{\eta}+\frac{\eta}{t_R}\big)\sigma(z)
		+l(z)\sigma(z)+Ad(z)^2,
	\end{aligned}
\end{equation}
where $A$ is a large positive constant to be determined. 
Notice that at the origin 
\begin{equation}\label{def1-barrier-origin}
	\begin{aligned}
		w(0) =\varphi(0)=u(0), \quad 
		w_{x^n}(0) =\underline{u}_{x^n}(0)+\frac{\eta}{t_R},
	\end{aligned}
\end{equation}
\begin{equation}\label{def2-barrier-origin}
	\begin{aligned}
		\mathfrak{g}_{\alpha\bar\beta} 
		[w](0)
		=\underline{\mathfrak{g}}_{\alpha\bar\beta}(0)
		+\frac{\eta}{t_R}\sigma_{\alpha\bar\beta}(0)
		=(A_{t_R})_{\alpha\bar\beta}.
	\end{aligned}
\end{equation}

Let $T_1(z),\cdots,T_{n-1}(z)$ be an orthonormal basis
for the holomorphic tangent space of the level hypersurface
$\{\zeta:d(\zeta)=d(z)\}$ at $z$, so that
\begin{equation}
	\label{def1-T-vector}
	\begin{aligned}
		T_\alpha(0)=\frac{\partial}{\partial z^\alpha},
		\quad 1\leq\alpha\leq n-1.
	\end{aligned}
\end{equation}
In particular, by taking $\delta$ sufficiently small,
the $C^2$-norms of $T_\alpha$ are uniformly bounded
for $0<\tau\leq1$. 
Denote
 \begin{equation}
 	\label{def1-T-coefficients}
 	T_\alpha=T_\alpha^i\frac{\partial}{\partial z^i}.
 \end{equation}
Then
\begin{equation}\label{def1-T-frame}
	\begin{aligned}
		T_\alpha^i(0) =\delta_{\alpha i}, 
		\quad T_\alpha d=0, \quad  
		T_\alpha \sigma 
		=-\tau\sum_{i=1}^n T_\alpha^i\bar z^i.
	\end{aligned}
\end{equation}

For a real $(1,1)$-form
$\Theta=\sqrt{-1}\Theta_{i\bar j}\, \mathrm{d} z^i\wedge \mathrm{d}\bar z^j$,
we define
\begin{equation}\label{def1-Lambda}
	\Lambda_\mu(\Theta)
	=\sum_{\alpha=1}^{n-1}
	\mu_\alpha T_\alpha^i\bar T_\alpha^j
	\Theta_{i\bar j}.
\end{equation}

\begin{lemma}\label{lemma1-barrier}
	Let $R_0$ and $\epsilon_0$ be as in \eqref{key1}. 
	Fix $R\geq R_0$. Let $w$ be as in \eqref{def1-barrier-w}.
	Assume $t_R>\frac{1}{2}$. Then
	there are parameters $\tau$, $A$, $l_i$ and $\delta$,
	depending only on the data under control, such that
	\begin{equation}\label{key1-estimate-barrier}
		\begin{aligned}
			\Lambda_\mu(\mathfrak{g}[w])
			\leq a\psi+b 
			\textrm{ in }\Omega_\delta, 
			\quad 
			u \leq w-\varepsilon\sigma 
			\textrm{ on }\partial\Omega_\delta,
		\end{aligned}
	\end{equation}
	for any $0<\varepsilon\leq1$.
Moreover, there exists a uniform positive constant $C$, independent of $R$, depending on $\psi\in C^2(\bar M)$, $\varphi\in C^4(\bar M)$, $\partial M$ and its derivatives up to fourth order, and other known data, such that
	\begin{equation}\label{key2-barrier-bound}
		|\mathfrak{g}[w]|_{C^0(\overline{\Omega}_\delta)}
		\leq C.
	\end{equation}
\end{lemma}

\begin{proof}
	By direct computation, we have
	\begin{equation}
		\label{compute1-Lambda-w}
		\begin{aligned}
			\Lambda_\mu(\mathfrak{g}[w])
			=\,&
			\sum_{\alpha=1}^{n-1}
			\mu_\alpha T_\alpha^i\bar T_\alpha^j
			\Big[\chi_{i\bar j}+\varphi_{i\bar j}
			+\Big(\underline{\eta}+\frac{\eta}{t_R}\Big)
			\sigma_{i\bar j}\Big] 
			+2Ad(z)\sum_{\alpha=1}^{n-1}
			\mu_\alpha T_\alpha^i\bar T_\alpha^j
			d_{i\bar j}\\
			\,&
			+\sum_{\alpha=1}^{n-1}
			\mu_\alpha T_\alpha^i\bar T_\alpha^j
			\Big(l(z)\sigma_{i\bar j}
			+l_i\sigma_{\bar j}+\sigma_i l_{\bar j}\Big).
		\end{aligned}
	\end{equation}
	Here we use $T_\alpha d=0$ for all $1\leq\alpha\leq n-1$. 
	
	Next, we plan to estimate the quantity
	$\Lambda_\mu(\mathfrak{g}[w])-a\psi-b$
	in $\Omega_\delta$.
	
	\begin{itemize}
		
		\item
		At the origin, 
		$T_\alpha^i(0)=\delta_{\alpha i}$ and $(A_{t_R})_{\alpha\bar\beta}(0)$ is diagonal.
		Together with \eqref{def1-subsolution-pure-tangential}
		and \eqref{def1-b}, we have
		\begin{equation}
			\label{estimate1-identity-1}
			\begin{aligned}
				\,&\sum_{\alpha=1}^{n-1}
				\mu_\alpha T_\alpha^i\bar T_\alpha^j
				\Big(\chi_{i\bar j}+\varphi_{i\bar j}
				+\big(\underline{\eta}+\frac{\eta}{t_R}\big)
				\sigma_{i\bar j}\Big)(0)
				\\
				=\,&
				\sum_{\alpha=1}^{n-1}
				\mu_\alpha \Big(\chi_{\alpha\bar\alpha}+\varphi_{\alpha\bar\alpha}
				+\big(\underline{\eta}+\frac{\eta}{t_R}\big)\sigma_{\alpha\bar\alpha}\Big)(0)
				\\
				=\,&
				\sum_{\alpha=1}^{n-1}
				\mu_\alpha\Big(\chi_{\alpha\bar\alpha}+
				\underline{u}_{\alpha\bar\alpha}
				+\frac{\eta}{t_R}\sigma_{\alpha\bar\alpha}
				\Big)(0) 
				=
				\sum_{\alpha=1}^{n-1}
				\mu_\alpha\widetilde{\lambda}'_\alpha
				=a\psi_0+b. 
				\nonumber
			\end{aligned}
		\end{equation} 
		Consequently, there are complex constants $k_i$ such that
		\begin{equation}\label{estimate1-part1}
			\begin{aligned}
				&\sum_{\alpha=1}^{n-1}
				\mu_\alpha T_\alpha^i\bar T_\alpha^j
				\Big(\chi_{i\bar j}+\varphi_{i\bar j}
				+\Big(\underline{\eta}+\frac{\eta}{t_R}\Big)
				\sigma_{i\bar j}\Big)(z) 
				\\
				=\,&
				a\psi(z)+b+
				\sum_{i=1}^n(k_i z^i+\bar k_i\bar z^i)
				+O(|z|^2).
			\end{aligned}
		\end{equation}

		\item
		Note that
		\begin{equation}
			\label{yuan3-buchong2}
			\begin{aligned}
				\sum_{\alpha=1}^{n-1}
				\mu_\alpha T_\alpha^i\bar T_\alpha^j(z)
				=\sum_{\alpha=1}^{n-1}
				\mu_\alpha T_\alpha^i\bar T_\alpha^j(0)
				+O(|z|) 
				=\sum_{\alpha=1}^{n-1}
				\mu_\alpha\delta_{\alpha i}\delta_{\alpha j}
				+O(|z|),  
			\end{aligned}
		\end{equation}
		and
		\begin{equation}
			\label{c3-yuan3}
			\sum_{\alpha=1}^{n-1}
			\mu_\alpha\sigma_{\alpha\bar\alpha}(z)
			=
			\sum_{\alpha=1}^{n-1}
			\mu_\alpha\sigma_{\alpha\bar\alpha}(0)+O(|z|).
		\end{equation} 
		Combining with \eqref{def1-key5}, one can pick
		$\tau,\delta$ sufficiently small such that
		\begin{equation} 
			\begin{aligned}
				\sum_{\alpha=1}^{n-1}
				\mu_\alpha T_\alpha^i\bar T_\alpha^j
				d_{i\bar j} 
				=\,&
				\sum_{\alpha=1}^{n-1}
				\mu_\alpha(\sigma_{\alpha\bar\alpha}(z)+\tau) 
				+
				\sum_{\alpha=1}^{n-1}\mu_\alpha
				\Big(T_\alpha^i\bar T_\alpha^j(z)
				-T_\alpha^i\bar T_\alpha^j(0)\Big)
				d_{i\bar j}\\
				\leq \,& 
				-a_1+\tau\sum_{\alpha=1}^{n-1}\mu_\alpha+O(|z|) 
				\leq -a_1+\tau+O(|z|) \leq-\frac{a_1}{2}.
				\nonumber
			\end{aligned}
		\end{equation}
		Here we use
		$0<\mu_\alpha<1$ and 
		$\sum_{\alpha=1}^{n-1}\mu_\alpha\leq1$.  
		Consequently,
		\begin{equation}\label{estimate1-part2}
			\begin{aligned}
				2Ad(z)\sum_{\alpha=1}^{n-1}
				\mu_\alpha T_\alpha^i\bar T_\alpha^jd_{i\bar j}
				&\leq-a_1Ad(z) =-a_1A\sigma(z)-a_1A\tau|z|^2.
			\end{aligned}
		\end{equation}
		
		\item
		From
		$
		\sum_{i=1}^n T_\alpha^i\sigma_i
		=-\tau\sum_{i=1}^n T_\alpha^i\bar z^i,
		$
		we have
		\begin{equation} 
			\begin{aligned}
				\sum_{\alpha=1}^{n-1}
				\mu_\alpha T_\alpha^i\bar T_\alpha^j
				(l_i\sigma_{\bar j}+\sigma_i l_{\bar j}) 
				=\,& 
				-\tau\sum_{\alpha=1}^{n-1}
				\mu_\alpha T_\alpha^i\bar T_\alpha^j
				(l_i z^j+\bar z^i\bar l_j)
				\\
				=\,& 
				-\tau\sum_{\alpha=1}^{n-1}
				\mu_\alpha(l_\alpha z^\alpha
				+\bar l_\alpha\bar z^\alpha)
				+O( |z|^2).  \nonumber
			\end{aligned}
		\end{equation} 
		
		On the other hand, by \eqref{yuan3-buchong2}
		and \eqref{c3-yuan3},
		\begin{equation} 
			\begin{aligned}
				l(z)\sum_{\alpha=1}^{n-1}
				\mu_\alpha T_\alpha^i\bar T_\alpha^j
				\sigma_{i\bar j} 
				=l(z)\sum_{\alpha=1}^{n-1}
				\mu_\alpha\sigma_{\alpha\bar\alpha}(0)
				+O(|z|^2).
				\nonumber 
			\end{aligned}
		\end{equation} 
		Thus
		\begin{equation}\label{estimate1-part3}
			\begin{aligned}
				\,&\sum_{\alpha=1}^{n-1}
				\mu_\alpha T_\alpha^i\bar T_\alpha^j
				\Big(l(z)\sigma_{i\bar j}
				+l_i\sigma_{\bar j}+\sigma_i l_{\bar j}\Big)
				\\
				 =\,& l(z)\sum_{\alpha=1}^{n-1}
				\mu_\alpha\sigma_{\alpha\bar\alpha}(0) 
			 -\tau\sum_{\alpha=1}^{n-1}
				\mu_\alpha(l_\alpha z^\alpha
				+\bar l_\alpha\bar z^\alpha)
				+O( |z|^2).
			\end{aligned}
		\end{equation}
		
	\end{itemize}
	
	%Putting these together, we obtain
	Putting \eqref{estimate1-part1}, \eqref{estimate1-part2} and \eqref{estimate1-part3} together, we obtain
%	\begin{equation}\label{together1}
%		\begin{aligned}
%			\Lambda_\mu(\mathfrak{g}[w])-a\psi-b
%			\leq \,& 
%			\sum_{\alpha=1}^{n-1}
%			2\mathfrak{Re}
%			\left\{
%			z^\alpha\Big(
%			k_\alpha-\tau\mu_\alpha l_\alpha
%			+l_\alpha\sum_{\beta=1}^{n-1}
%			\mu_\beta\sigma_{\beta\bar\beta}(0)
%			\Big)\right\}
%			\\ \,&
%			+2\mathfrak{Re} 
%			\left\{
%			z^n\Big(
%			k_n+l_n\sum_{\beta=1}^{n-1}
%			\mu_\beta\sigma_{\beta\bar\beta}(0)
%			\Big)\right\}
%			\\
%			\,&
%			-a_1A\sigma(z)-a_1A\tau |z|^2+O(|z|^2).
%		\end{aligned}
%	\end{equation} 
	\begin{equation}\label{together1}
	\begin{aligned}
		\Lambda_\mu(\mathfrak{g}[w])-a\psi-b
		\leq \,& 
		\sum_{\alpha=1}^{n-1}
		2\mathfrak{Re}
		\left\{
		z^\alpha\Big(
		k_\alpha-\tau\mu_\alpha l_\alpha
		+l_\alpha\sum_{\beta=1}^{n-1}
		\mu_\beta\sigma_{\beta\bar\beta}(0)
		\Big)\right\}
		\\ \,&
		+2\mathfrak{Re} 
		\left\{
		z^n\Big(
		k_n+l_n\sum_{\beta=1}^{n-1}
		\mu_\beta\sigma_{\beta\bar\beta}(0)
		\Big)\right\}
%		\\
%		\,&
		-a_1A d(z)+C'|z|^2.
		\nonumber
	\end{aligned}
\end{equation} 
	In \eqref{def1-barrier-l}, we take
	\begin{equation}\label{chosen-1}
		l_\alpha=-\frac{k_\alpha}
		{\displaystyle\sum_{\beta=1}^{n-1}
			\mu_\beta\sigma_{\beta\bar\beta}(0)-\tau\mu_\alpha} 
		\textrm{ for }
		1\leq\alpha\leq n-1, 
		\,\,
		\textrm{ and }
		\,\,
		l_n=-\frac{k_n}
		{\displaystyle\sum_{\beta=1}^{n-1}
			\mu_\beta\sigma_{\beta\bar\beta}(0)}.
	\end{equation} 
	From $0<\mu_\alpha< 1$ and \eqref{def1-key5}, we see
	that such $l_i$ are all well-defined and uniformly bounded. 
	Consequently, %by \eqref{together1},
	if $A\geq  \frac{C'}{a_1\tau}$ then 
	\begin{equation}
		\label{estimate-Lambda-final}
		\begin{aligned}
			\Lambda_\mu(\mathfrak{g}[w])-a\psi-b
			\leq
%			\,& -a_1Ad(z)+C|z|^2\\
%			=\,& 
			-a_1A\sigma(z)+(C'-a_1A\tau)|z|^2 \leq 0.
		\end{aligned}
	\end{equation}
	
	It remains to verify the boundary value condition
	in \eqref{key1-estimate-barrier}. 
	Clearly, on $\partial M\cap\overline{\Omega}_\delta$,
	\[
	u(z)-w(z)+\varepsilon\sigma(z)
	=-A\tau^2|z|^4\leq0.
	\]
	On the other hand, on $M\cap\partial B_\delta(0)$,
	for any $0<\varepsilon\leq1$, we have
	\begin{align*}
		u(z)-w(z)+\varepsilon\sigma(z)
		%   		\\
		%   		=\,&u(z)-\varphi(z)
		%   		-\Big(\underline{\eta}+\frac{\eta}{t_R}
		%   		+l(z)-\varepsilon+2A\tau\delta^2\Big)\sigma(z)
		%   		 -A\sigma^2(z)-A\tau^2\delta^4 
		\leq \,& 
		\Big(|\underline{\eta}|+2|\eta|+2\sup_i|l_i|\delta+1
		-2A\tau\delta^2\Big)\sigma(z)
		\\ \,&
		+u(z)-\varphi(z)  
		-A\tau^2\delta^4
		\leq  -\frac{A\tau^2\delta^4}{2},
	\end{align*}
	provided that
	\[
	A\tau^2\delta^4\geq2\sup_M|u-\varphi|,
	\quad
	2A\tau\delta^2\geq 1+|\underline{\eta}|+2|\eta|+2\sup_i|l_i|\delta.
	\] 
	The proof of \eqref{key1-estimate-barrier} is then
	completed by choosing $0<\tau,\delta\ll1$ and $A\gg1$.
	
	Finally, from the construction of $w$ and \eqref{def1-T}, we have
	\[
	|\mathfrak{g}[w]|_{C^0(\overline{\Omega}_\delta)}
	%\leq C'\Big(1+|\underline{\eta}|	+\frac{\eta}{t_R}+\sup_i|l_i|+A\Big)
	\leq C,  
	\quad 
	\textrm{  independently
		of  } R.
	\]
	We emphasize that all the constants in the above estimates
	are independent of $R$.
\end{proof}

Let $w$ be as in Lemma~\ref{lemma1-barrier}.
From the construction and discussion above, 
there is a uniform positive constant $C_1$  such that
\begin{equation}
	\label{estimate2-w-bound}
	\begin{aligned} 
|\mathfrak{g}[w]|_{C^0(\overline{\Omega}_\delta)}
		 +|\sqrt{-1}\partial\overline{\partial}\sigma|_{C^0(
		 	\overline{\Omega}_\delta)}
		 \leq C_1, 		 \quad \textrm{  independently	of  } R.
	\end{aligned}
\end{equation}

In what follows, we   consider the case $R=R_1$,
where we fix 
\begin{equation}\label{def1-R1}
	R_1=\max\{R_0,1+C_1\}.
\end{equation} 
Without loss of generality, we assume $t_{R_1}>1/2$. 
Recall that
\[
\widehat{\lambda}
= (\lambda'[A_{t_{R_1}}],R_1)
=(\widetilde{\lambda}'_1,\cdots,
\widetilde{\lambda}'_{n-1},R_1),
\quad
f(\widehat{\lambda})=\psi_0.
\]
Since $\frac{1}{2}<t_{R_1}\leq T$ by \eqref{def1-T}, there exists a uniform positive
constant $C_2$ depending on
$|\underline{u}|_{C^2(\overline M)}$,
$|\nabla u|_{C^0(\partial M)}$, $R_1$ and other known
data under control, such that
\[
|\widehat{\lambda}|\leq C_2.
\]
Thus $\widehat{\lambda}$ belongs to a compact subset
of $\Gamma$. Indeed, denote
\[
\mathrm{X}=\Big\{\lambda\in\Gamma:
|\lambda|\leq C_2,\quad
f(\lambda)\geq \inf_M \psi\Big\}.
\]
By the nondegeneracy assumption
\eqref{nondegenerate},  
$\mathrm{X}$ is a compact subset in $\Gamma$. 
Consequently, there is a uniform positive constant $a_2$
such that
\begin{equation}
	\label{def1-a2-lower}
	\frac{f_n(\widehat{\lambda})}
	{1+\displaystyle\sum_{\alpha=1}^{n-1}
		f_\alpha(\widehat{\lambda})}
	\geq
	\min_{\lambda\in\mathrm{X}}
	\frac{f_n(\lambda)}
	{1+\displaystyle\sum_{\alpha=1}^{n-1}
		f_\alpha(\lambda)}
	=:a_2>0.
\end{equation}

On $\bar\Omega_\delta$, we define
\begin{equation}\label{def1-h}
	h(z)=w(z)-\varepsilon\sigma(z),
\end{equation}
where $0<\varepsilon\ll1$ is a uniform constant
to be determined.

\begin{lemma}
	\label{lemma1-u-h-comparison}  
	Let $R=R_1$ be as in \eqref{def1-R1}, and let $w$ be as in Lemma \ref{lemma1-barrier}.
	We have
	$ 	u\leq h $ in 
	$\Omega_\delta,$
	provided that $\varepsilon$ is sufficiently small.
\end{lemma}

\begin{proof}
	 By Lemma \ref{lemma1-barrier} and \eqref{estimate2-w-bound},
	for any $0<\varepsilon\leq1$, we have
	%   	\begin{equation}\label{def2-h-bound}
		%   		\begin{aligned}
			%   			|\mathfrak{g}[h]|_{C^0(\overline{\Omega}_\delta)}
			%   			\leq C_1,  	
			%   		\end{aligned}
		%   	\end{equation}
	\begin{equation}
		\label{comparision1-h-u-positive}
		\begin{aligned}
			\Lambda_\mu(\mathfrak{g}[h])
			\leq  a\psi+b+C_1\varepsilon
			\textrm{ in }\Omega_\delta, 
			\quad 
			u \leq h \textrm{ on }\partial\Omega_\delta.
		\end{aligned}
	\end{equation}
	Here we use
	$\sum_{\alpha=1}^{n-1}\mu_\alpha\leq1$ and $0<\mu_\alpha<1$.
	
	We argue by contradiction. 
	If not, by $u-h\big|_{\partial\Omega_\delta}\leq 0$, 
	then $u-h$ attains its
	positive maximum at some interior point
	$z_0'\in\Omega_\delta$.
	
	At $z_0'$, we have
$
	\mathfrak{g}[h]\geq\mathfrak{g}[u].
$
	In particular, at $z_0'$, $h$ is admissible and
	\begin{equation}
		\label{inequality1-h-admissible}
		F(\mathfrak{g}[h])\geq F(\mathfrak{g}[u])
		=\psi(z_0').
	\end{equation}
	
	Let $T_1,\cdots,T_{n-1}$ be as in \eqref{def1-T-coefficients}, and let $T_n$
	be a unit vector orthogonal to $T_1,\cdots,T_{n-1}$
	with respect to $\omega$.
	At $z_0'$, denote 
	\begin{equation}
		\label{def2-H-matrix}
		\begin{aligned}
			H_{i\bar j}
			=T_i^p\bar T_j^q
			\mathfrak{g}_{p\bar q}[h],
			%=\mathfrak{g}[h](T_i,\bar T_j),
			\quad
			H=(H_{i\bar j}),\quad
			H'=(H_{\alpha\bar\beta}).
		\end{aligned}
	\end{equation}
	By the symmetry of $f$, $F(H)=F(\mathfrak{g}[h])$ at $z_0'$. Moreover, by  \eqref{estimate2-w-bound},
	\begin{equation} 
			R_1-H_{n\bar n}\geq 1. \nonumber 
	\end{equation}

	Denote by
	$\lambda'(H')=(\lambda'_1[h],\cdots,\lambda'_{n-1}[h])$
	the eigenvalues of $H'$ with
	$\lambda'_1[h]\leq\cdots\leq\lambda'_{n-1}[h]$. 
	By the concavity of $f$ and \eqref{inequality1-h-admissible}, follow the treatment in the proof of \cite[Proposition 9.4]{yuan1-complex}, we obtain  at $z_0'$
	\begin{equation} 
		\begin{aligned}
			f(\lambda'(H'),H_{n\bar n})
			\geq F(H)=F(\mathfrak{g}[h])\geq\psi(z_0').  \nonumber
		\end{aligned}
	\end{equation}
	Moreover,
	$(\lambda'(H'),H_{n\bar n})\in\Gamma$. 
	%	Applying \eqref{def1-concavity} at $(\lambda'(H'),H_{n\bar n})$, 
	Combining the concavity of $f$,	we conclude that 
	\begin{equation} 
		\begin{aligned}
			\sum_{\alpha=1}^{n-1}
			f_\alpha(\widehat{\lambda})
			(\lambda'_\alpha[h]-\widetilde{\lambda}'_\alpha)
			+f_n(\widehat{\lambda})(H_{n\bar n}-R_1) 
			\geq\psi(z_0')-\psi_0. \nonumber
		\end{aligned}
	\end{equation} 
	Together with  \cite[Lemma 6.2]{CNS3}, and \eqref{def1-mu}, \eqref{def1-b} as well as \eqref{def1-a2-lower}, we derive 
	\begin{equation} 
		\begin{aligned}
			\Lambda_\mu(\mathfrak{g}[h])(z_0')
			=\sum_{\alpha=1}^{n-1}
			\mu_\alpha H_{\alpha\bar\alpha} \geq\sum_{\alpha=1}^{n-1}
			\mu_\alpha\lambda'_\alpha[h]  \geq a\psi(z_0')+b+a_2,
			\nonumber
		\end{aligned}
	\end{equation}
	which contradicts   \eqref{comparision1-h-u-positive}, provided that
	\begin{equation}
		\label{def1-choice-epsilon}
		\varepsilon=\min\Big\{1,\frac{a_2}{1+2C_1}\Big\}.
	\end{equation}
	%This proves Lemma \ref{def1-comparison}.

\end{proof}

\begin{proof}
	[Proof of Lemma~\ref{lemma1-tR}]

	Note  $u(0)=\varphi(0)=h(0)$.
	By  Lemma \ref{lemma1-u-h-comparison}, we have $u_{x^n}(0)\leq h_{x^n}(0)$.  
	Thus
	% 	\[
	% 	u_{x^n}(0)
	% 	\leq\underline{u}_{x^n}(0)
	% 	+\frac{\eta}{t_{R_1}}-\varepsilon.
	% 	\]
	% 	%   That is,
	% 	%   \[
	% 	%   \eta\leq\frac{\eta}{t_{R_1}}-\varepsilon,
	% 	%   \]
	% 	%   and hence
	% 	Hence  
	$ 	1-t_{R_1}
	\geq \frac{\varepsilon}{\varepsilon+\eta}.$
	% 	\begin{equation}\label{def1-tR1-bound}
		% 		t_{R_1}\leq\frac{1}{1+\varepsilon/\eta},
		% 		\textrm{ i.e., } 
		% 		1-t_{R_1}
		% 		\geq \frac{\varepsilon}{\varepsilon+\eta}.
		% 		\nonumber
		% 	\end{equation}

\end{proof}

\subsection{Proof of Proposition \ref{proposition-quar-yuan2}}
\label{subsec-4-2}

Fix $z_0\in \partial M$. 
%By an appropriate unitary transformation, we can further assume  $\mathfrak{g}_{\alpha\bar\beta}$ is diagonal at $z_0$. 
The discussion will be given at $z_0$.  
Let $R_0$ and $\epsilon_0$ be as in  \eqref{key1}. 
For $R\geq R_0$,  define   
\begin{equation}
	\label{def1-AR}
	\begin{aligned}
		\bm{A}(R) =
		\begin{pmatrix}
			\mathfrak{{g}}_{\alpha\bar \beta} &\mathfrak{g}_{\alpha\bar n}\\
			\mathfrak{g}_{n\bar \beta}& R  
		\end{pmatrix}, 
		\quad 
		\bm{D}(R,\epsilon)=	\begin{pmatrix}
			\mathfrak{g}_{\alpha\bar\beta}-(1-t_{R})\epsilon {\bm I}_{n-1} & \bm{O} \\
			\bm{O}^T & R
		\end{pmatrix},  
	\end{aligned}
\end{equation}
\begin{equation}
	\label{def2-AR}
	\begin{aligned}
		\bm{D}'(R,\epsilon)=	\begin{pmatrix}
			\underline{\mathfrak{g}}_{\alpha\bar\beta}-\epsilon {\bm I}_{n-1} & \bm{O} \\
			\bm{O}^T & R
		\end{pmatrix},
		\quad 
		\bm{D}''(R)=	\begin{pmatrix}
			(A_{t_R})_{\alpha\bar\beta}  & \bm{O} \\
			\bm{O}^T & R
		\end{pmatrix}.
	\end{aligned}
\end{equation}

Let $R_1$ and $\epsilon_1$ be as in Lemma \ref{lemma1-tR}.  By \eqref{410-buchong}, 
%   \begin{equation}
	%   	\label{410-buchong-2}
	%   	\begin{aligned}
		%   		\mathfrak{g}_{\alpha\bar\beta}  
		%   		=  (1-t_{R_1})\underline{\mathfrak{g}}_{\alpha\bar\beta}
		%   		+t_{R_1}(A_{t_{R_1}})_{\alpha\bar\beta}. 
		%   	\end{aligned}
	%   \end{equation} 
\begin{equation}
	\label{410-buchong-3}
	\begin{aligned}
		\bm{D}(R_1,\epsilon_0) =(1-t_{R_1}) \bm{D}'(R_1,\epsilon_0) + t_{R_1}\bm{D}''(R_1).  
	\end{aligned}
\end{equation} 
By the definition of $t_{R_1}$, 
\begin{equation}
	\begin{aligned} 
		F(\bm{D}''(R_1)) \geq \psi.  \nonumber
	\end{aligned}
\end{equation}
By \eqref{key1},
\begin{equation}
\label{key1-2}
\begin{aligned}
	F(\bm{D}'(R_1,\epsilon_0))=	f(\underline{\lambda}'-\epsilon_0\vec{\bf 1}_{n-1},R_1) > \psi+ \epsilon_0.  \nonumber
\end{aligned}
\end{equation} 
Note that $\frac{1}{2}\leq t_{R_1}$.  
From the proof of  Lemma \ref{lemma1-tR},  
\[
1-t_{R_1}\geq\epsilon_1 :=\frac{\varepsilon}{\varepsilon+\eta}.
\] 
Together with \eqref{410-buchong-3}, the concavity assumption implies 
\begin{equation}
	\label{441-buchong-3}
	\begin{aligned} 
		F(\bm{D}(R_1,\epsilon_0)) \geq  
		(1-t_{R_1})F(\bm{D}'(R_1,\epsilon_0)) 
		+t_{R_1} F(\bm{D}''(R_1)) 
		\geq   \psi +\epsilon_1 \epsilon_0.  
	\end{aligned}
\end{equation}  
As denoted in \eqref{yuan3-buchong6}, ${\lambda}'=\lambda'(\mathfrak{g}_{\alpha\bar\beta})$, which is uniformly bounded according to \eqref{yuan3-buchong5}.  
%\eqref{ineq2-bdy}.
Denote $\varepsilon_1=\epsilon_0\epsilon_1$. Then $(1-t_{R_1})\epsilon_0\geq \varepsilon_1$ and 
\begin{equation}
	\label{key2}
	\begin{aligned} 
		f(\lambda'-\varepsilon_1\vec{\bf 1}_{n-1}, R_1)
		=\,&
		F\left(
		\begin{pmatrix}
			\mathfrak{g}_{\alpha\bar\beta}-\varepsilon_1 {\bm I}_{n-1} & \bm{O} \\
			\bm{O}^T & R_1
		\end{pmatrix}
		\right)
		\\
		\geq \,&
		F(\bm{D}(R_1,\epsilon_0)) 
		\geq   \psi +  \varepsilon_1.
	\end{aligned}
\end{equation}

Pick  $\epsilon=\frac{ \varepsilon_1}{4}$ in Lemma  \ref{yuan's-quantitative-lemma}. Then 
%as in \cite{yuan-regular-DP} 
we set
\begin{equation}
	\label{def1-R-c}
	\begin{aligned}
		R_c\equiv \,& \frac{8(2n-3)}{ \varepsilon_1}\sum_{\alpha=1}^{n-1} | \mathfrak{g}_{\alpha\bar n}|^2 	 	  
		+ 2(n-1)   \sum_{\alpha=1}^{n-1}|\lambda'|+2n\varepsilon_1 
		+2R_1.   \nonumber
	\end{aligned}
\end{equation}  
According to Lemma \ref{yuan's-quantitative-lemma},
the eigenvalues $\lambda[\bm{A}(R_c)]$ of $\bm{A}(R_c)$
%(possibly with an order)    (possibly with a proper permutation)
(possibly with an appropriate order)
shall behave like
\begin{equation}
	\label{lemma12-yuan}
	\begin{aligned}
		\lambda_{\alpha}[\bm{A}(R_c)]\geq   {\lambda}'_{\alpha}-\frac{\varepsilon_1}{4} \,  \textrm{ for all } 1\leq \alpha\leq  n-1,   
		\, 
		\textrm{ and } \, 
		\lambda_{n}[\bm{A}(R_c)]\geq  R_c. 
		\nonumber
	\end{aligned}
\end{equation}
Together with \eqref{key2}, we obtain
\begin{equation}
	\label{yuan-k1}
	\begin{aligned}
		f(\lambda[A(R_c)]) 
		\geq f(\lambda'-\frac{\varepsilon_1}{4}\vec{\bf 1}_{n-1},R_c)
		>\psi. \nonumber
	\end{aligned}
\end{equation}
Note also that $	f(\lambda[A(\mathfrak{g}_{n\bar n})])=\psi$. 
We get $\mathfrak{g}_{n\bar n} < R_c. $
%      \begin{equation}
	%   	\begin{aligned} 
		%   		\mathfrak{g}_{n\bar n} \leq R_c. 
		%   	\end{aligned}
	%   \end{equation}
The proof is complete.

\subsection{Completion of the proof of Theorem \ref{thm1-1}}
By \cite[Theorem 1.3]{yuan1-complex}, we have 
\begin{equation}
	\begin{aligned} 
		\sup_{M} |\partial\overline{\partial}u| \leq C(1+\sup_{M}|\nabla u|^2+	\sup_{\partial M} |\partial\overline{\partial}u|).  \nonumber
	\end{aligned}
\end{equation}
Together with Theorem \ref{thm1-bdy}, we obtain  
\begin{equation}
	\begin{aligned} 
		\sup_{M} |\partial\overline{\partial}u| \leq C(1+\sup_{M}|\nabla u|^2). \nonumber 
	\end{aligned}
\end{equation} 
Using the blow-up argument 
initiated by \cite{Dinew2017Kolo},  developed by \cite{Gabor}, and
further extended by \cite{yuan1-complex},
we can derive the gradient estimate and then establish the   Hessian estimate \eqref{Hessian-estimate1}. 
Then we can prove  Theorem \ref{thm1-1} by the standard continuity method.

\section{The Dirichlet problem for the deformed Hermitian-Yang-Mills equation}
\label{sec5-dHYM}

Consider the Dirichlet problem for 
the  critical or supercritical phase 
dHYM equation  
\begin{equation}    	
	\label{dHYM1-dirichlet}
	\sum_{j=1}^n \arctan\lambda_j[\chi+\sqrt{-1}\partial\overline{\partial}u]=\theta  \textrm{ in } \bar M,  
	\quad u=\varphi \textrm{ on } \partial M,
\end{equation} 
where $\theta$ is a constant with  
$(n-2)\frac{\pi}{2}\leq \theta<n\frac{\pi}{2}.$
For this Dirichlet problem, we prove

\begin{theorem}
	\label{thm1-bdy-dHYM} 
	
	Fix  $ \theta\in [(n-2)\frac{\pi}{2}, n\frac{\pi}{2})$ and  $\varphi \in C^{4}(\partial M)$. Assume the Dirichlet problem \eqref{dHYM1-dirichlet}  admits a $C^{2}$  subsolution $\underline{u}$. Then any   solution $u \in C^{3}(M) \cap C^{2}(\bar{M})$ to the Dirichlet problem  satisfies
	\[
	\sup _{\partial M}  |\partial\overline{\partial}u|_\omega \leq   C\Big(1+\sup _{M}|\nabla u|_\omega^{2}\Big),
	\]
	where $C$ is a %uniform 
	positive constant depending on  $|\nabla u|_{C^{0}(\partial M)}$, $|\underline{u}|_{C^{2}(\bar{M})}$, $|\varphi|_{C^{4}(\bar{M})}$, and $\partial M$ up to fourth-order derivatives, and other known data under control. %(but not on $\left.\sup _{M}|\nabla u|\Big)$.
	
\end{theorem}

\subsection{Set-up}  

To prove Theorem \ref{thm1-bdy-dHYM},
similar to Propositions \ref{mix-general} and \ref{proposition-quar-yuan2},  it suffices to derive 
\begin{equation}
	\label{quanti-mix-derivative-00-2} 
	|\mathfrak{g}_{\alpha \bar n}(z_0)|\leq  C\Big(1+\sup_{M}|\nabla u|\Big)\, \mbox{ for any } z_0\in\partial M, %\nonumber
\end{equation}
and
\begin{equation}
	\label{yuan-prop1-2}
	\begin{aligned}
		\mathfrak{g}_{n\bar n}(z_0)
		\leq   C\Big(1 +  \sum_{\alpha=1}^{n-1} |\mathfrak{g}_{\alpha\bar n}(z_0)|^2\Big),\, \mbox{ for all }  z_0\in\partial M.   
	\end{aligned}
\end{equation}

The formal estimate \eqref{quanti-mix-derivative-00-2} was obtained in \cite{yuan1-dHYM}. 
The main issue left open is to derive the  boundary estimate \eqref{yuan-prop1-2} for double normal derivative. 
The proof is  different from that of 
%Theorem \ref{thm1-bdy}, 
Proposition \ref{proposition-quar-yuan2}, since 
the critical phase dHYM operator is not of concavity. 
To overcome this, a key ingredient is \cite[Lemma 2.1]{YuanY2006PAMS}, which states that
$\partial\Gamma^\theta$ is convex for each $ \theta\in [(n-2)\frac{\pi}{2}, n\frac{\pi}{2})$. This implies that
\begin{equation}
	\label{key1-dHYM}
	\begin{aligned} 
		\sum_{i=1}^n \arctan[t\lambda_i+(1-t)\mu_i] \geq \theta, \quad
		\textrm{ for all } \lambda, \, \mu\in\bar\Gamma^\theta, \,\, 1\leq t\leq 1. 
	\end{aligned}
\end{equation}

Fix $z_0\in\partial M$. We choose  local %holomorphic
complex coordinates   \eqref{goodcoordinate1} with the origin at $z_0$.
As in Subsection \ref{subsec72}, 
we
denote 
\begin{equation} 	
	\label{yuan3-buchong6-dHYM} 
	\begin{aligned} 	
			{\lambda}'=
		({\lambda}'_1,\cdots,{\lambda}'_{n-1})
		=\lambda'(\mathfrak{g}')
		=\lambda'(  {\mathfrak{g}}_{\alpha\bar\beta}),
		%=\lambda'( {\mathfrak{g}}_{\alpha\bar\beta}),	
		%= \lambda_{\omega'}(  {\mathfrak{g}}_{\alpha\bar\beta}),
		\\
		\underline{\lambda}'=(\underline{\lambda}'_1,\cdots,\underline{\lambda}'_{n-1})
		=\lambda'( \underline{\mathfrak{g}}')
		=\lambda'( \underline{\mathfrak{g}}_{\alpha\bar\beta}),	
		%\equiv  \lambda_{\omega'}( \underline{\mathfrak{g}}_{\alpha\bar\beta}),
		\nonumber
	\end{aligned}
\end{equation}  
and   $\eta=(u-\underline{u})_{x^n}(0)$,
\begin{equation}
	\label{A_t-dHYM}
	\begin{aligned}
		A_t=\sqrt{-1}
		\, \Big[ \underline{\mathfrak{g}}_{\alpha\bar\beta}+ \frac{\eta}{t}\sigma_{\alpha\bar\beta}\Big] 
		\,\mathrm{d}z^\alpha\wedge \mathrm{d}\bar z^\beta. \nonumber 
	\end{aligned}
\end{equation}
For the subsolution, we have   uniform positive constants $R_0$ and $\epsilon_0$ such that
\begin{equation}
	\label{key1-dHYM2}
	\begin{aligned}
		\sum_{\alpha=1}^{n-1} 
		\arctan(\underline{\lambda}_\alpha'-\epsilon_0) + \arctan R_0> \theta. 
	\end{aligned}
\end{equation} 

Fix $R\geq R_0$. 
Let $t_R$ be the first value of $t$
as we decrease $t$ from $+\infty$ to $\frac{1}{2}$ such that
\begin{equation}\label{def1-tR-dHYM}
	\sum_{\alpha=1}^{n-1} \arctan \lambda'_{\alpha}(A_{t_R})= \theta-\arctan R. 
\end{equation}
If no such $t$ exists, we then set $t_R=\frac{1}{2}$.
From the definition, 	$\frac{1}{2}\leq t_R\leq T$ holds for a uniform positive constant $T$, independently of $R$. 
%Notice that at this stage we do not know whether $t_R<1$.  We prove that 

\begin{lemma}\label{lemma1-tR-dHYM}  
	Let  $R_0$ be as  in \eqref{key1-dHYM2}.
	There exist  uniform positive constants  $\epsilon_1$ and $R_1$ with $R_1\geq R_0$,
	depending only on the data under control, such that
	\[
	1-t_{R_1}\geq \epsilon_1.
	\]
\end{lemma}

Fix $R\geq R_0$. 
For simplicity, we write  
\begin{equation}
	\label{def1-tilde-lambda-dHYM}
	\begin{aligned}
		\widetilde{\lambda}'
		=(\widetilde{\lambda}'_1,\ldots,\widetilde{\lambda}'_{n-1})
		=\lambda'(A_{t_R})
		\textrm{ and } \widehat{\lambda}=(\widetilde{\lambda}', R).
	\end{aligned}
\end{equation}  
Without loss of generality, we assume
$
t_R>\frac{1}{2}.
$
In this case, by the definition of $t_R$, 
\begin{equation}
	\label{def1-t-R-dHYM}
	\sum_{\alpha=1}^{n-1} 
	\arctan\widetilde{\lambda}'_{\alpha}= \theta-\arctan R. 
\end{equation}
For $1\leq \alpha\leq n-1$, we denote
\begin{equation}
	\label{def1-mu-dHYM}
	\begin{aligned} 
		\mu_\alpha = \frac{	1}{\sum_{\beta=1}^{n-1} 		\frac{1}{1+(\widetilde{\lambda}'_\beta)^2}} \cdot 	\frac{1}{1+(\widetilde{\lambda}'_\alpha)^2}.    
	\end{aligned}
\end{equation} 
Write
\begin{equation}
	\label{def1-b-dHYM}
	\begin{aligned} 
		b=\sum_{\alpha=1}^{n-1}
		\mu_\alpha \widetilde{\lambda}'_\alpha
		=
		\frac{1}{\sum_{\beta=1}^{n-1} 		\frac{1}{1+(\widetilde{\lambda}'_\beta)^2}} \cdot 	\sum_{\alpha=1}^{n-1}		
		\frac{\widetilde{\lambda}'_\alpha}{1+(\widetilde{\lambda}'_\alpha)^2}.  
	\end{aligned}
\end{equation}

By the convexity and symmetry 
of the level set $\partial\Gamma^\theta$,
\begin{equation}
	(\mu_{\alpha}-\mu_\beta)(\widetilde{\lambda}'_\beta-\widetilde{\lambda}'_\alpha)\geq 0, \quad \forall 1\leq \alpha<\beta\leq n-1.
\end{equation}  
We may assume that $A_{t_R}$ is diagonal at the origin, with
$
\widetilde{\lambda}'_1\leq\cdots\leq
\widetilde{\lambda}'_{n-1}.
$
Then  
\begin{equation}
	\begin{aligned}  
		\mu_1\geq \mu_2\geq \cdots\geq \mu_{n-1}>0. 
		%\quad \sum_{\alpha=1}^{n-1}\mu_\alpha=1. \nonumber
	\end{aligned}
\end{equation}
By the convexity of the level set $\partial\Gamma^\theta$ (\cite{YuanY2006PAMS}), 
for any $(\nu',R)\in \Gamma^\theta$
\begin{equation}
	\label{key2-dHYM}
	\begin{aligned}   
		\sum_{\alpha=1}^{n-1}	\mu_{\alpha}  \nu'_\alpha >  b.
	\end{aligned}
\end{equation}
By \eqref{key1-dHYM2},
$(\underline{\lambda}'-\epsilon_0 \vec{\bf 1}_{n-1},R)\in\Gamma^\theta$. 
Assume $\underline{\lambda}'_1\leq \cdots\leq \underline{\lambda}'_{n-1}.$
Applying \cite[Lemma 6.2]{CNS3}, 
 and $\sum \mu_\alpha=1$, we obtain 
\begin{equation}
	\label{def1-negative-dHYM}
	\begin{aligned}   
		\sum_{\alpha=1}^{n-1}	\mu_{\alpha} \mathfrak{\underline{g}}_{\alpha\bar\alpha} 
		\geq 
		\sum_{\alpha=1}^{n-1}	\mu_{\alpha} \underline{\lambda}'_\alpha  >   \epsilon_0+b.
	\end{aligned}
\end{equation}

Since $(A_{t_R})_{\alpha\bar\beta}$ is diagonal
at the origin, as in \eqref{def1-key4}  we obtain 
\begin{equation}\label{def1-key5-dHYM}
	-\sum_{\alpha=1}^{n-1}
	\mu_\alpha\sigma_{\alpha\bar\alpha}
	\geq\frac{t_R\epsilon_0}{\eta}
	\geq \frac{\epsilon_0}{1+2\sup_{\partial M}|\nabla(u-\underline{u})|}
	=:a_1'>0.
\end{equation} 
We emphasize that the positive constant $a_1'$ in \eqref{def1-key5-dHYM}
is independent of $R$.

%As in Subsection \ref{subsec-4-1},
Let $d(z)=\sigma(z)+\tau|z|^2$, and let $T_1(z),\cdots,T_{n-1}(z)$ be an orthonormal basis
for the holomorphic tangent space of the level hypersurface
$\{\zeta:d(\zeta)=d(z)\}$ at $z$.   Take
$$
w(z)=\varphi(z)
+\big(\underline{\eta}+\frac{\eta}{t_R}\big)\sigma(z)
+l(z)\sigma(z)+Ad(z)^2.  
$$

For $\Theta=\sqrt{-1}\Theta_{i\bar j}\,\mathrm{d}z^i \wedge \mathrm{d}\bar z^j$, 
write
$\Lambda_\mu(\Theta)
=\sum_{\alpha=1}^{n-1}
\mu_\alpha T_\alpha^i\bar T_\alpha^j
\Theta_{i\bar j}.$
%   As in \eqref{def1-barrier-w}, take
%$
%   		w(z)=\varphi(z)
%   		+\Big(\underline{\eta}+\frac{\eta}{t_R}\Big)\sigma(z)
%   		+l(z)\sigma(z)+Ad(z)^2.  
%$ 
Follow closely the computation in the proof of 
Lemma \ref{lemma1-barrier}, we can prove that
\begin{lemma}
	\label{lemma1-barrier-dHYM}
	Let $R_0$ and $\epsilon_0$ be as in \eqref{key1-dHYM}. 
	Fix $R\geq R_0$.  
	%Let $w$ be as in \eqref{def1-barrier-w}. 
	Assume $t_R>\frac{1}{2}$. Then
	there are parameters $\tau$, $A$, $l_i$ and $\delta$,
	depending only on the data under control, such that for any $0<\varepsilon\leq1$
	\begin{equation}\label{key1-estimate-barrier-dHYM}
		\begin{aligned}
			\Lambda_\mu(\mathfrak{g}[w])
			\leq  b 
			\textrm{ in }\Omega_\delta, 
			\quad 
			u \leq w-\varepsilon\sigma 
			\textrm{ on }\partial\Omega_\delta.
		\end{aligned}
	\end{equation}  
	%   	 \begin{equation}\label{def1-Lambda-dHYM}
		%   		\Lambda_\mu(\Theta)
		%   		=\sum_{\alpha=1}^{n-1}
		%   		\mu_\alpha T_\alpha^i\bar T_\alpha^j
		%   		\Theta_{i\bar j}.
		%   	\end{equation}
	%   	Moreover, there is a uniform positive constant $C$,
	%   	independently of $R$, such that
	%   	\begin{equation}\label{key2-barrier-bound-dHYM}
		%   		|\mathfrak{g}[w]|_{C^0(\overline{\Omega}_\delta)}
		%   		\leq C.
		%   	\end{equation}
\end{lemma}

\subsection{Proof of Lemma \ref{lemma1-tR-dHYM}}

For simplicity, we write 
$\tilde{f}(\lambda) =\sum_{i=1}^n \arctan\lambda_i.$
Similar to \eqref{estimate2-w-bound}, we can conclude that
$$
|\mathfrak{g}[w]|_{C^0(\overline{\Omega}_\delta)}
+|\sqrt{-1}\partial\overline{\partial}\sigma|_{C^0(
	\overline{\Omega}_\delta)}
\leq C_1, 
\quad \textrm{  independently
	of  } R.
$$

In what follows, we   consider the case $R=R_1$,
where we fix 
\begin{equation}\label{def1-R1-dHYM}
	R_1=\max\{R_0,1+C_1\}. \nonumber
\end{equation}
Without loss of generality, we assume $t_{R_1}>\frac{1}{2}$. 
Fix $0<\varepsilon\leq1$. Let $h(z)=w(z)-\varepsilon\sigma(z)$ be as in \eqref{def1-h}. 
Similar to 
%\eqref{def2-h-bound} and 
\eqref{comparision1-h-u-positive}, we get
%   \begin{equation}\label{def2-h-bound-dHYM}
	%   	\begin{aligned}
		%   		|\mathfrak{g}[h]|_{C^0(\overline{\Omega}_\delta)}
		%   		\leq C_1,  	
		%   	\end{aligned}
	%  \end{equation}
\begin{equation}\label{comparision1-h-u-positive-dHYM}
	\begin{aligned}
		\Lambda_\mu(\mathfrak{g}[h])
		\leq  b+C_1\varepsilon
		\textrm{ in }\Omega_\delta, 
		\quad 
		u \leq h \textrm{ on }\partial\Omega_\delta.
	\end{aligned}
\end{equation}

\begin{lemma}
	For sufficiently small  $\varepsilon$, we have
	$u\leq h$ in $ \Omega_\delta.$
	%   	 \begin{equation}
		%   	 	\label{def1-comparison-dHYM}
		%   	 	u\leq h \textrm{ in }\Omega_\delta.
		%   	 \end{equation} 
\end{lemma}

\begin{proof}
	If not,   $u-h$ attains its
	positive maximum at an interior point
	$z_0'\in\Omega_\delta$.
	At $z_0'$, 
	\begin{equation}
		\label{inequality1-h-admissible-dHYM}
		\mathfrak{g}[h] \geq  \mathfrak{g}[u]. 
	\end{equation}

	Let $T_1,\cdots,T_{n-1}$ be as above and let $T_n$
	be a unit vector orthogonal to $T_1,\cdots,T_{n-1}$
	with respect to $\omega$.
	At $z_0'$, as in \eqref{def2-H-matrix} denote 
	\begin{equation} 
		\begin{aligned}
			H_{i\bar j}
			=T_i^p\bar T_j^q
			\mathfrak{g}_{p\bar q}[h],\quad
			H=(H_{i\bar j}),\quad
			H'=(H_{\alpha\bar\beta}). \nonumber
		\end{aligned}
	\end{equation} Denote by
	$\lambda'(H')=(\lambda'_1[h],\cdots,\lambda'_{n-1}[h])$
	the eigenvalues of $H'$ with
	$\lambda'_1[h]\leq\cdots\leq\lambda'_{n-1}[h]$.   
	%	\begin{equation}
		%		\begin{aligned}  
			%			\tilde{f}(\lambda) =	\sum_{i=1}^n \arctan\lambda_i.
			%			\nonumber 
			%		\end{aligned}
		%	\end{equation}
	By the symmetry of $\tilde{f}$ and \eqref{inequality1-h-admissible-dHYM}, 	at $z_0'$
	\begin{equation}
		\begin{aligned}
			\tilde{f}(\lambda [H])=\tilde{f}(\lambda(\mathfrak{g}[h]))\geq \tilde{f}(\lambda(\mathfrak{g}[u]))= \theta. \nonumber
		\end{aligned}
	\end{equation} 
	%Here we also use \eqref{inequality1-h-admissible-dHYM}. 
	Moreover,  $H_{n\bar n}-R_1 \leq -1.$
	%	 \begin{equation} 
		%	 	H_{n\bar n}\leq C_1\leq R_1-1.
		%	 \end{equation}
	Similar to the treatment in the proof of 
	\cite[Proposition 9.4]{yuan1-complex}, by the convexity of $\partial\Gamma^{\theta_0}$ with $\theta_0=\tilde{f}(\lambda[H])$,
	%for each $\theta\in [(n-2)\frac{\pi}{2}, n\frac{\pi}{2})$, 
	we deduce that
	\begin{equation}\label{def1-H-concavity-dHYM}
		\begin{aligned}
			\sum_{\alpha=1}^{n-1} \arctan\lambda'_\alpha[h]+\arctan H_{n\bar n} 
			=\tilde{f}(\lambda'_\alpha[h],H_{n\bar n})
			\geq 	\tilde{f}(\lambda[H])\geq\theta.
			\nonumber
		\end{aligned}
	\end{equation}

Let $\mu_\alpha$ and $b$ be as in \eqref{def1-mu-dHYM} and \eqref{def1-b-dHYM}, respectively, with $R=R_1$.
Write $a'=\frac{1}{1+R_1^2}
		\cdot \frac{1}{\sum_{\beta=1}^{n-1}\frac{1}{1+
				(\widetilde{\lambda}'_\beta)^2}}.$
	Again, using the convexity of $\partial\Gamma^\theta$, we know
	\begin{equation}
		\begin{aligned}   
			\sum_{\alpha=1}^{n-1} \mu_\alpha \lambda'_\alpha[h] - b + a'(H_{n\bar n}-R_1) \geq 0.  \nonumber
		\end{aligned}
	\end{equation} 
	%  \begin{equation}
		%	\begin{aligned}  
			%  	  a'=\frac{1}{1+R_1^2}
			%  	\cdot \frac{1}{\sum_{\beta=1}^{n-1}\frac{1}{1+
					%  			(\widetilde{\lambda}'_\beta)^2}}.\nonumber 
			%  	\end{aligned}
		%  \end{equation}
	Note $	\mu_1\geq \mu_2\geq \cdots\geq \mu_{n-1}>0.$
	Together with \cite[Lemma 6.2]{CNS3}
	\begin{equation}\label{def1-support-H2-dHYM}
		\begin{aligned}
			\Lambda_\mu(\mathfrak{g}[h])(z_0')
			=\sum_{\alpha=1}^{n-1}
			\mu_\alpha H_{\alpha\bar\alpha} \geq
			\sum_{\alpha=1}^{n-1}\mu_\alpha\lambda'_\alpha[h] \geq b+a',
			\nonumber
		\end{aligned}
	\end{equation}   
	which contradicts   \eqref{comparision1-h-u-positive-dHYM} if we take 
	$\varepsilon=\min\Big\{1,\frac{a'}{ 1+2C_1}\Big\}.$ 
	Thus $u-h\leq 0$ in $\Omega_\delta$.  
\end{proof}

\begin{proof}
	[Proof of Lemma \ref{lemma1-tR-dHYM}]
	Similar to the proof of  Lemma \ref{lemma1-tR},
	by maximum principle,  
	\begin{equation}  
		1-t_{R_1}
		\geq \frac{\varepsilon}{\varepsilon+\eta}.
		\nonumber
	\end{equation}
\end{proof}

\subsection{Proof of \eqref{yuan-prop1-2}}

%[Proof of boundary estimate for double normal derivative]
Let $\bm{A}(R)$, $\bm{D}(R,\epsilon)$,  $\bm{D}'(R,\epsilon)$,  $\bm{D}''(R)$ be as in Subsection \ref{subsec-4-2}. 
From   
\eqref{key1-dHYM2} and  \eqref{def1-t-R-dHYM},
we get $	\lambda[\bm{D}'(R_1,\epsilon_0)]\in \Gamma^\theta$ and 
$ \lambda[\bm{D}''(R_1)] \in \bar\Gamma^\theta. $
%   \begin{equation}
	%   	\begin{aligned} 
		%   		\lambda[\bm{D}'(R_1,\epsilon_0)]\in \Gamma^\theta, \quad 
		%   		\lambda[\bm{D}''(R_1)] \in \bar\Gamma^\theta.  \nonumber
		%   	\end{aligned}
	%   \end{equation} 
Together with  \eqref{410-buchong-3}, the convexity of $\partial\Gamma^\theta$ implies  
\begin{equation}
	\begin{aligned} 
		\tilde{f}(\lambda[\bm{D}(R_1,\epsilon_0)]) \geq \theta. \nonumber
	\end{aligned}
\end{equation}
This plays a similar role to \eqref{441-buchong-3}.
The rest of the proof is similar to that of Proposition \ref{proposition-quar-yuan2}.
% in Subsection \ref{subsec-4-2}.

\subsection{Completion of the proof of Theorem \ref{thm1-dHYM}}

Fix $t\in [0,1]$. Let  $\varphi^t=t\varphi$, $\underline{u}^t=t\underline{u}$, and $\chi^t=t\chi+(1-t) [\arctan\frac{\theta}{n}] \cdot \omega$. 
Consider 
\begin{equation}    	
	\label{dHYM1-dirichlet-t}
	\sum_{j=1}^n \arctan\lambda_j[\chi^t+\sqrt{-1}\partial\overline{\partial}u^t]=\theta  \textrm{ in } \bar M,  
	\quad u^t=\varphi^t \textrm{ on } \partial M,
\end{equation} 
Using \eqref{key1-dHYM}, one can verify that $\underline{u}^t$ is a subsolution to \eqref{dHYM1-dirichlet-t}. 
By \cite{yuan1-dHYM}, 
for \eqref{dHYM1-dirichlet-t} we have 
\begin{equation}
	\begin{aligned} 
		\sup_{\bar M} |\partial\overline{\partial}u^t| \leq C(1+\sup_{M}|\nabla u^t|^2+	\sup_{\partial M} |\partial\overline{\partial}u^t|).  \nonumber
	\end{aligned}
\end{equation}
This extends the  second-order estimate 
due to Collins-Jacob-Yau \cite{Collins-Jacob-Yau2020} and Fu-Yau-Zhang \cite{Fu-Yau-Zhang2-2026} on closed K\"ahler manifolds.
Together with Theorem \ref{thm1-bdy-dHYM},   
\begin{equation}
	\begin{aligned} 
		\sup_{\bar M} |\partial\overline{\partial}u^t| \leq C(1+\sup_{M}|\nabla u^t|^2). \nonumber 
	\end{aligned}
\end{equation} 
This allows us to apply Fu-Yau-Zhang's \cite{Fu-Yau-Zhang2-2026} blow-up argument to derive the gradient estimate and then the Hessian estimate \eqref{Hessian-estimate1}.

% \medskip 

\bigskip
% \noindent{\bf Acknowledgements}.
%\subsubsection*{Acknowledgements} 
%The author was supported by  the National Natural Science Foundation of China
%Research partially supported by the National Natural Science Foundation of China, grant 11801587.

% \bigskip 
%\noindent{\bf Acknowledgements}.
% \subsubsection*{Acknowledgements} 
% \small

%    Bibliographies can be prepared with BibTeX using amsplain,
%    amsalpha, or (for "historical" overviews) natbib style.
%\bibliographystyle{amsplain}
%    Insert the bibliography data here.

%
%%\medskip
%%\bigskip
%%    Bibliographies can be prepared with BibTeX using amsplain,
%%    amsalpha, or (for "historical" overviews) natbib style.
%\bigskip
%
%%\small
%%\bibliographystyle{amsplain}
%%    Insert the bibliography data here.
%
%
%
%
%%\bigskip
%%    Bibliographies can be prepared with BibTeX using amsplain,
%%    amsalpha, or (for "historical" overviews) natbib style.
%% \bigskip
%
%%\medskip
%
%%\small
%%\bibliographystyle{amsplain}
%%    Insert the bibliography data here.
%
%%\small
%% \bibliographystyle{amsplain}
%%   Insert the bibliography data here.
%% \bibliographystyle{alpha}%elsarticle/plain/unsrt/alpha/abbrv/siam/elsarticle-num 
%
%
%\bibliographystyle{plain}%elsarticle/plain/unsrt/alpha/abbrv/siam/elsarticle-num
%\bibliography{YUAN-bib-7}

\begin{thebibliography}{99}


\bibitem{Boucksom2012}
S\'ebastien Boucksom.
\newblock Monge-{A}mp\`ere equations on complex manifolds with boundary.
\newblock In {\em Complex {M}onge-{A}mp\`ere equations and geodesics in the
	space of {K}\"ahler metrics}, volume 2038 of {\em Lecture Notes in Math.},
pages 257--282. Springer, Heidelberg, 2012.

\bibitem{CKNS2}
Luis~A. Caffarelli, J.~J. Kohn, L.~Nirenberg, and J.~Spruck.
\newblock The {D}irichlet problem for nonlinear second-order elliptic
equations. {II}. {C}omplex {M}onge-{A}mp\`ere, and uniformly elliptic,
equations.
\newblock {\em Comm. Pure Appl. Math.}, 38(2):209--252, 1985.

\bibitem{CNS3}
Luis~A. Caffarelli, Louis Nirenberg, and Joel Spruck.
\newblock The {D}irichlet problem for nonlinear second-order elliptic
equations. {III}. {F}unctions of the eigenvalues of the {H}essian.
\newblock {\em Acta Math.}, 155(3-4):261--301, 1985.

\bibitem{Caffarelli2000Yuan}
Luis~A. Caffarelli and Yu~Yuan.
\newblock A priori estimates for solutions of fully nonlinear equations with
convex level set.
\newblock {\em Indiana Univ. Math. J.}, 49(2):681--695, 2000.

\bibitem{ChenG-2021}
Gao Chen.
\newblock The {J}-equation and the supercritical deformed
{H}ermitian-{Y}ang-{M}ills equation.
\newblock {\em Invent. Math.}, 225(2):529--602, 2021.

\bibitem{Chen}
Xiuxiong Chen.
\newblock The space of {K}\"ahler metrics.
\newblock {\em J. Differential Geom.}, 56(2):189--234, 2000.

\bibitem{Collins-Jacob-Yau2020}
Tristan~C. Collins, Adam Jacob, and Shing-Tung Yau.
\newblock {$(1,1)$} forms with specified {L}agrangian phase: a priori estimates
and algebraic obstructions.
\newblock {\em Camb. J. Math.}, 8(2):407--452, 2020.

\bibitem{Collins2019Picard}
Tristan~C. Collins and Sebastien Picard.
\newblock The {D}irichlet problem for the {$k$}-{H}essian equation on a complex
manifold.
\newblock {\em Amer. J. Math.}, 144(6):1641--1680, 2022.

\bibitem{Collins-Yau2021}
Tristan~C. Collins and Shing-Tung Yau.
\newblock Moment maps, nonlinear {PDE} and stability in mirror symmetry, {I}:
geodesics.
\newblock {\em Ann. PDE}, 7(1):Paper No. 11, 73, 2021.

\bibitem{Dinew2017Kolo}
S.~Dinew and S.~Kolodziej.
\newblock Liouville and {C}alabi-{Y}au type theorems for complex {H}essian
equations.
\newblock {\em Amer. J. Math.}, 139(2):403--415, 2017.

\bibitem{Fu-Yau-Zhang2-2026}
Jixiang Fu, Shing-Tung Yau, and Dekai Zhang.
\newblock The critical {LYZ} equation in {K}\"ahler geometry.
\newblock {\em arXiv: 2511.21492}, 2025.

\bibitem{Guan1998The}
Bo~Guan.
\newblock The {D}irichlet problem for complex {M}onge-{A}mp\`ere equations and
regularity of the pluri-complex {G}reen function.
\newblock {\em Comm. Anal. Geom.}, 6(4):687--703, 1998.

\bibitem{Guan12a}
Bo~Guan.
\newblock Second-order estimates and regularity for fully nonlinear elliptic
equations on {R}iemannian manifolds.
\newblock {\em Duke Math. J.}, 163(8):1491--1524, 2014.

\bibitem{Guan1993Spruck}
Bo~Guan and Joel Spruck.
\newblock Boundary-value problems on {$\mathbb{S}^n$} for surfaces of constant
{G}auss curvature.
\newblock {\em Ann. of Math. (2)}, 138(3):601--624, 1993.

\bibitem{Guan2002Spruck}
Bo~Guan and Joel Spruck.
\newblock The existence of hypersurfaces of constant {G}auss curvature with
prescribed boundary.
\newblock {\em J. Differential Geom.}, 62(2):259--287, 2002.

\bibitem{GuanP2002The}
Pengfei Guan.
\newblock The extremal function associated to intrinsic norms.
\newblock {\em Ann. of Math. (2)}, 156(1):197--211, 2002.

\bibitem{Hoffman1992Boundary}
David Hoffman, Harold Rosenberg, and Joel Spruck.
\newblock Boundary value problems for surfaces of constant {G}auss curvature.
\newblock {\em Comm. Pure Appl. Math.}, 45(8):1051--1062, 1992.

\bibitem{HouMaWu2010}
Zuoliang Hou, Xi-Nan Ma, and Damin Wu.
\newblock A second order estimate for complex {H}essian equations on a compact
{K}\"ahler manifold.
\newblock {\em Math. Res. Lett.}, 17(3):547--561, 2010.

\bibitem{LiSY2004}
Song-Ying Li.
\newblock On the {D}irichlet problems for symmetric function equations of the
eigenvalues of the complex {H}essian.
\newblock {\em Asian J. Math.}, 8(1):87--106, 2004.

\bibitem{Lian2020Zhang}
Yuanyuan Lian and Kai Zhang.
\newblock Boundary pointwise {$C^{1,\alpha}$} and {$C^{2,\alpha}$} regularity
for fully nonlinear elliptic equations.
\newblock {\em J. Differential Equations}, 269(2):1172--1191, 2020.

\bibitem{LinCM-2023Adv}
Chao-Ming Lin.
\newblock The deformed {H}ermitian-{Y}ang-{M}ills equation, the
{P}ositivstellensatz, and the solvability.
\newblock {\em Adv. Math.}, 433:Paper No. 109312, 71, 2023.

\bibitem{LinCM-arXiv23}
Chao-Ming Lin.
\newblock On the solvability of general inverse $\sigma_k$ equations.
\newblock {\em arXiv:2310.05339}, 2023.

\bibitem{Mooney2024Savin}
Connor Mooney and Ovidiu Savin.
\newblock Non {$C^1$} solutions to the special {L}agrangian equation.
\newblock {\em Duke Math. J.}, 173(15):2929--2945, 2024.

\bibitem{Nadirashvili2013Vluaduct}
Nikolai Nadirashvili and Serge Vl\u{a}du\c{t}.
\newblock Singular solutions of {H}essian elliptic equations in five
dimensions.
\newblock {\em J. Math. Pures Appl. (9)}, 100(6):769--784, 2013.

\bibitem{Phong-Sturm2010}
Duong~H. Phong and Jacob Sturm.
\newblock The {D}irichlet problem for degenerate complex {M}onge-{A}mpere
equations.
\newblock {\em Comm. Anal. Geom.}, 18(1):145--170, 2010.

\bibitem{Gabor}
G\'{a}bor Sz\'{e}kelyhidi.
\newblock Fully non-linear elliptic equations on compact {H}ermitian manifolds.
\newblock {\em J. Differential Geom.}, 109(2):337--378, 2018.

\bibitem{Wang2013Yuan}
Dake Wang and Yu~Yuan.
\newblock Singular solutions to special {L}agrangian equations with subcritical
phases and minimal surface systems.
\newblock {\em Amer. J. Math.}, 135(5):1157--1177, 2013.

\bibitem{Yau78}
Shing~Tung Yau.
\newblock On the {R}icci curvature of a compact {K}\"ahler manifold and the
complex {M}onge-{A}mp\`ere equation. {I}.
\newblock {\em Comm. Pure Appl. Math.}, 31(3):339--411, 1978.

\bibitem{yuan1-complex}
Rirong Yuan.
\newblock Fully non-linear elliptic equations on complex manifolds.
\newblock {\em Ann. PDE}, 12(2):Paper No. 30, 60, 2026.

\bibitem{yuan1-dHYM}
Rirong Yuan.
\newblock On the {D}irichlet problem for deformed {H}ermitian-{Y}ang-{M}ills
equations.
\newblock {\em Submitted}, 2026.

\bibitem{YuanY2006PAMS}
Yu~Yuan.
\newblock Global solutions to special {L}agrangian equations.
\newblock {\em Proc. Amer. Math. Soc.}, 134(5):1355--1358, 2006.

 
\end{thebibliography}
%
%
%
%\end{document}

%\bigskip
%    Bibliographies can be prepared with BibTeX using amsplain,
%    amsalpha, or (for "historical" overviews) natbib style.
% \bigskip

%\medskip
%\small
%\bibliographystyle{amsplain}
%    Insert the bibliography data here.

\end{document}